\documentclass[11pt,letterpaper,reqno]{amsart}
\usepackage[T1]{fontenc}
\usepackage{lmodern,amssymb,mathtools}
\usepackage{microtype}
\DeclareMicrotypeSet[expansion]{bodytext}{
  encoding={T1},family={rm*},series={md*},
  size={normalsize,small,footnotesize}}
\UseMicrotypeSet[expansion]{bodytext}
\usepackage[letterpaper,width=6.05in,height=8.65in,centering,
            headheight=8pt,headsep=14pt,footskip=12pt]{geometry}
\usepackage[hidelinks]{hyperref}
\usepackage{bookmark}
\hypersetup{
  pdfauthor={Zhibing Zhang},
  pdftitle={Liouville criteria at the vorticity exponent 15/8 for the stationary Navier-Stokes equations in R3},
  pdfsubject={Dirichlet energy, Lorentz norms on balls and annuli, and distribution functions at small amplitudes}
}

\makeatletter
\@ifundefined{subjclassname@2020}{%
  \@namedef{subjclassname@2020}{\textup{2020} Mathematics Subject Classification}}{}
\makeatother

\newtheorem{theorem}{Theorem}[section]
\newtheorem{corollary}[theorem]{Corollary}
\newtheorem*{weakannuli}{Corollary to Theorem~\ref{rings}}
\newtheorem{lemma}{Lemma}[section]
\newtheorem{proposition}[lemma]{Proposition}
\newtheorem{remark}[theorem]{Remark}
\numberwithin{equation}{section}

\newcommand{\R}{\mathbb R}
\newcommand{\Z}{\mathbb Z}
\newcommand{\divg}{\operatorname{div}}
\newcommand{\curl}{\operatorname{curl}}
\newcommand{\M}{\mathcal M}
\newcommand{\CZ}{\mathcal R}
\newcommand{\la}{\lesssim}
\newcommand{\av}{\mathop{\mathrm{avg}}}
\newcommand{\ind}{\mathbf 1}
\newcommand{\dx}{\,\mathrm dx}
\newcommand{\dz}{\,\mathrm dz}
\newcommand{\dt}{\,\mathrm dt}
\newcommand{\norm}[1]{\lVert #1\rVert}
\newcommand{\supp}{\operatorname{supp}}

\newcommand{\LL}{\mathcal L}
\newcommand{\eps}{\varepsilon}
\newcommand{\dd}{\mathrm d}
\newcommand{\avgN}[2]{\left(\av_{B_{#1}}|#2|^2\,\dd z\right)^{1/2}}

\allowdisplaybreaks[2]
\title[Liouville criteria for the stationary Navier--Stokes equations]%
  {Liouville criteria at the vorticity exponent $15/8$\\
   for the stationary Navier--Stokes equations in $\R^3$}

\makeatletter
\renewcommand{\@setauthors}{%
  \begin{center}
    \normalfont\normalsize\authors\par
    \vspace{-3pt}
  \end{center}%
}
\makeatother
\author[Zhibing Zhang]{Zhibing Zhang\\[0.3em]
  {\small School of Mathematics and Statistics, Anqing Normal University}\\
  {\small Anqing 246133, China}\\[0.3em]
  {\small \texttt{zhibingzhang29@126.com}}}


\begin{document}

\begin{abstract}
Let $(u,P)$ be a smooth solution of the stationary Navier--Stokes equations
in $\R^3$ with $u(x)\to0$ at infinity. We prove that $u\equiv0$ if the
vorticity $\omega=\curl u$ belongs to $L^{15/8,q}(\R^3)$ for some
$0<q<\infty$. No a priori bound on the Dirichlet integral is needed.
More generally, the Dirichlet integral is finite if the $L^{15/8,q}$
quasi-norm of $\omega$ on $B_R$ is $O((\log R)^{1/q})$. Under this bound,
$u\equiv0$ if the same quasi-norm is $o((\log R)^{1/q})$ along a sequence
$R\to\infty$. We also give criteria on annuli whose width depends on $q$.
In particular, a uniform weak $L^r$ bound on $\omega$ over $R<|x|<2R$
implies $u\equiv0$ for $1<r<15/8$. Under a global weak $L^{15/8}$ bound
on $\omega$, we deduce $u\equiv0$ from a condition on the distribution
of velocity, pressure or vorticity at small amplitudes. If we replace
the decay assumption by $u(x)=o(|x|)$ at infinity, the same Liouville
criteria imply that $u$ is constant.
The proof uses local quadratic approximation and a signed kernel to
control the Bernoulli flux at multiple truncation heights.
\end{abstract}

\maketitle

\section{Introduction and main results}\label{intro}
Let $u\colon\R^3\to\R^3$ and $P\colon\R^3\to\R$ be smooth and satisfy
\begin{equation}\label{ns}
 -\Delta u+(u\cdot\nabla)u+\nabla P=0,\qquad
 \divg u=0\quad\text{in }\R^3,\qquad
 \lim_{|x|\to\infty}u(x)=0 .
\end{equation}
Write $\omega=\curl u$, $B_R=\{x:|x|<R\}$ and $A_R=\{x:R<|x|<2R\}$.
The classical Liouville problem asks whether every solution of
\eqref{ns} with finite Dirichlet integral has $u\equiv0$ \cite{Galdi}.
We derive finite energy from conditions on the vorticity and then ask
when the flux through large annuli forces that energy to vanish.

The classical $L^{9/2}$ velocity criterion gives the $L^{9/5}$
vorticity criterion by the Sobolev and Calder\'on--Zygmund inequalities
\cite[Remark~1.2]{ChaeWolf}. Wu \cite[Theorem~1.1 and Proposition~6.1]{Wu}
proved that a global weak $L^r$ bound on $\omega$ suffices for
$9/5\le r<r_*$. Here $r_*$ is the unique root in $(9/5,2)$ of
\[
 r_*^3-2r_*^2-19r_*+36=0,\qquad r_*=1.870963541397\ldots .
\]
Wu combines a quotient identity for the vorticity and the Bernoulli
function with weighted trace estimates on level surfaces. We estimate
the Bernoulli flux directly. A signed kernel cancels the polynomial
part of the stress, while orthogonality of the local quadratic
approximation error removes a harmonic pressure term. Both cancellations
enter the flux estimate in Proposition~\ref{one}.

Llerena \cite[Corollary~1]{Llerena} proved that a uniform
$L^{9/5}(A_R)$ bound on $\omega$ implies $u\equiv0$. Dong, Ma and Zhang
\cite[Theorems~1.1 and~1.2]{DMZ} showed that for bounded solutions
the velocity is constant under growth conditions on
$\norm{\nabla u}_{L^r(B_{2R}\setminus B_{3R/2})}$ for $1\le r\le3/2$,
with a logarithmic improvement for $1\le r<6/5$.

The Sobolev conjugate of $15/8$ is $5$. At this velocity exponent,
Seregin and Wang \cite[Theorem~1.1(i)]{SW} obtain a finite Dirichlet
integral if, for some $3\le h\le\infty$,
\[
 \liminf_{R\to\infty}R^{1/15}\norm u_{L^{5,h}(A_R)}<\infty,
 \qquad \frac1{15}=\frac23-\frac35 .
\]
Even for $h=5$, this condition does not follow from $L^5(\R^3)$
integrability alone. Section~\ref{comparison} gives a smooth
divergence-free field in $L^5(\R^3)$ with vorticity in $L^{15/8}(\R^3)$
for which the weighted annular norm tends to infinity.

By Theorem~\ref{rings}, a uniform weak $L^r(A_R)$ bound on $\omega$
implies $u\equiv0$ for $1<r<15/8$. Thus the global weak $L^r$ criterion
extends to $[r_*,15/8)$. At $r=15/8$, Theorem~\ref{balls} gives
$u\equiv0$ for every finite second Lorentz index.

Throughout the paper we use
\begin{equation}\label{indices}
 p=\frac{15}{8},\qquad p^*=\frac{3p}{3-p}=5,\qquad
 \kappa=\frac{15}{11},\qquad s=\frac52,\qquad \frac1\infty=0 .
\end{equation}
For a measurable function $f$ on $E\subseteq\R^3$, write
$d_{f,E}(a)=|\{x\in E:|f(x)|>a\}|$ for $a>0$ and $d_f=d_{f,\R^3}$.
For $0<d<\infty$ we define the Lorentz quasi-norm by
\[
 \norm f_{d,h;E}=
 \begin{cases}
 \displaystyle\left(d\int_0^\infty
       \big[a\,d_{f,E}(a)^{1/d}\big]^h\,\frac{\dd a}{a}\right)^{1/h},
       &0<h<\infty,\\[5pt]
 \displaystyle\sup_{a>0}a\,d_{f,E}(a)^{1/d},&h=\infty.
 \end{cases}
\]
Set $f_E^*(t)=\inf\{a>0:d_{f,E}(a)\le t\}$ for $t>0$ and $f^*=f_{\R^3}^*$.
By the layer-cake formula for $h<\infty$ and directly for $h=\infty$,
\[
 \norm f_{d,h;E}=\norm{t^{1/d}f_E^*(t)}_{L^h((0,\infty),\,\dd t/t)},
 \qquad \norm f_{d,d;E}=\norm f_{L^d(E)} .
\]
We use Euclidean norms for vectors and Frobenius norms for matrices.
The logarithms $\log$ and $\log_2$ have bases $e$ and $2$, respectively.

\subsection*{Main results}
\begin{theorem}[Balls]\label{balls}
Let $(u,P)$ satisfy \eqref{ns} and let $0<q\le\infty$. Set
\[
 F_q(R)=(\log R)^{-1/q}\norm{\omega}_{p,q;B_R},\qquad R\ge2 .
\]
\noindent\textnormal{\textbf{(i) Finite Dirichlet integral.}}
If $\limsup\limits_{R\to\infty}F_q(R)<\infty$, then
\begin{equation}\label{finite}
 \int_{\R^3}|\nabla u|^2\dx
   =\int_{\R^3}|\omega|^2\dx<\infty .
\end{equation}

\noindent\textnormal{\textbf{(ii) Vanishing.}}
If the bound in \textup{(i)} holds and $\liminf\limits_{R\to\infty}F_q(R)=0$,
then $u\equiv0$.
\end{theorem}

In particular, for every $0<q<\infty$,
\begin{equation}\label{global}
 \omega\in L^{15/8,q}(\R^3)
 \quad\Longrightarrow\quad F_q(R)\longrightarrow0
 \quad\Longrightarrow\quad u\equiv0 .
\end{equation}
When $q=p$, the two hypotheses for vanishing take the form
\[
 \int_{B_R}|\omega|^{15/8}\dx=O(\log R),\qquad
 \liminf_{R\to\infty}\frac1{\log R}\int_{B_R}|\omega|^{15/8}\dx=0 .
\]
At $q=\infty$, boundedness of $F_\infty$ is equivalent to
$\omega\in L^{15/8,\infty}(\R^3)$. In this case \eqref{finite} also
follows from Wu \cite[Lemma~2.2, (2.18)]{Wu}, who proved the energy
identity for global weak $L^r$ vorticity throughout $9/5\le r<2$.
Since $F_\infty$ is nondecreasing, a zero lower limit already forces
$\omega=0$. The annular norms need not be monotone in $R$.

\begin{theorem}[Annuli]\label{rings}
Let $(u,P)$ satisfy \eqref{ns} and let $p=15/8$.

\smallskip
\noindent\textnormal{\textbf{(i) Fixed annuli, \(0<q\le 5/2\).}}
On $A_R=\{x:R<|x|<2R\}$ we have
\[
 \begin{aligned}
 \limsup_{R\to\infty}\norm{\omega}_{p,q;A_R}<\infty
    &\quad\Longrightarrow\quad \text{\eqref{finite} holds},\\
 \lim_{R\to\infty}\norm{\omega}_{p,q;A_R}=0
    &\quad\Longrightarrow\quad u\equiv0 .
 \end{aligned}
\]

\begin{samepage}
\noindent\textnormal{\textbf{(ii) Expanding annuli, \(5/2<q\le\infty\).}}
For $R\ge2$, define
\begin{equation}\label{ringdef}
 \Omega_q(R)=\left\{x:R<|x|<R\,2^{(\log_2 R)^{1-5/(2q)}}\right\}.
\end{equation}
Then
\[
 \begin{aligned}
 \limsup_{R\to\infty}\norm{\omega}_{p,q;\Omega_q(R)}<\infty
    &\quad\Longrightarrow\quad \text{\eqref{finite} holds},\\
 \lim_{R\to\infty}\norm{\omega}_{p,q;\Omega_q(R)}=0
    &\quad\Longrightarrow\quad u\equiv0 .
 \end{aligned}
\]
\end{samepage}
\end{theorem}

The outer radius in \eqref{ringdef} equals $R^2$ at $q=\infty$ and
tends to $2R$ as $q\downarrow5/2$ for fixed $R$. For vorticity exponents
below $15/8$, a uniform weak bound on fixed annuli suffices.

\begin{weakannuli}[Weak bounds below $15/8$]
Assume \eqref{ns} and let $1<r<15/8$. If
\[
 \sup_{R\ge R_0}\norm{\omega}_{r,\infty;A_R}<\infty
 \qquad\text{for some }R_0>0,
\]
then $u\equiv0$.
\end{weakannuli}

\begin{proof}
Regard $u$ as a time-independent bounded solution on $\R^3\times(0,2)$.
The spatial derivative estimate of Koch, Nadirashvili, Seregin and
\v{S}ver\'ak \cite[\S\,4, (4.10)]{KNSS} gives $\norm{\nabla^2u}_\infty<\infty$.
For $0<h<1$, Taylor's formula yields
\[
 |\partial_i u(x)|\le \frac2h\sup_{B_1(x)}|u|+
                  \frac h2\norm{\nabla^2u}_\infty .
\]
Letting $|x|\to\infty$ and then $h\downarrow0$ gives
$\nabla u(x)\to0$ at infinity. Thus $M_R=\norm{\omega}_{L^\infty(A_R)}\to0$.
With $p=15/8$ and $r<p$ we have
\[
 \int_{A_R}|\omega|^p\dx
 =p\int_0^{M_R}a^{p-1}d_{\omega,A_R}(a)\,\dd a
 \le\frac{p}{p-r}\norm{\omega}_{r,\infty;A_R}^{r} M_R^{p-r}
 \longrightarrow0 .
\]
Apply Theorem~\ref{rings}\,\textup{(i)} with $q=p$.
\end{proof}

A global weak $L^r$ bound controls the weak quasi-norm on every annulus.
For $r=9/5$ the corollary also weakens the strong $L^{9/5}(A_R)$
hypothesis of Llerena \cite[Corollary~1]{Llerena} to a weak bound.
At $r=15/8$ the integral of $a^{p-r-1}$ diverges at zero.
At this endpoint we assume a global weak $L^{15/8}$ bound on the
vorticity and impose one additional condition along a sequence of
amplitudes tending to zero.

\begin{theorem}[Small amplitudes]\label{distribution}
Let $(u,P)$ satisfy \eqref{ns} with $\omega\in L^{15/8,\infty}(\R^3)$.
Choose the additive constant so that $P\in L^{5/2,\infty}(\R^3)$.
Any one of the following conditions implies $u\equiv0$ and $P\equiv0$.
\[
 \liminf_{a\downarrow0}a^5d_u(a)=0,\qquad
 \liminf_{a\downarrow0}a^{5/2}d_P(a)=0,\qquad
 \liminf_{a\downarrow0}a^{15/8}d_\omega(a)=0 .
\]
\end{theorem}

\begin{corollary}[Finite Lorentz indices and decay]\label{cor:decay}
Assume \eqref{ns}. If
\[
 \omega\in L^{15/8,q}(\R^3)\ \text{for some }0<q<\infty
 \qquad\text{or}\qquad
 |\omega(x)|=o(|x|^{-8/5})\quad (|x|\to\infty),
\]
then $u\equiv0$ and the normalized pressure vanishes.
\end{corollary}

\begin{proof}
For finite $q$, \eqref{global} gives $u\equiv0$. Under the decay assumption,
\[
 \norm{\omega}_{L^p(A_R)}
 \le |A_R|^{1/p}\sup_{A_R}|\omega|
 \la R^{8/5}\sup_{A_R}|\omega|=o(1).
\]
Thus Theorem~\ref{rings}\,\textup{(i)} with $q=p$ gives $u\equiv0$.
In either case \eqref{ns} makes $P$ constant.
\end{proof}

\begin{remark}[Vorticity and velocity gradient]\label{rem:gradient}
For solutions of \eqref{ns}, the hypotheses on $\omega$ in
Theorems~\ref{balls}--\ref{distribution} and their corollaries are
equivalent to the corresponding hypotheses on $\nabla u$. This includes
both boundedness and decay on annuli and, under the growth bound of
Theorem~\ref{balls}, the condition $\liminf\limits_{R\to\infty}F_q(R)=0$ on
balls. Under the global weak $L^p$ bound of Theorem~\ref{distribution},
we have
\[
 \liminf_{a\downarrow0}a^p d_\omega(a)=0
 \quad\Longleftrightarrow\quad
 \liminf_{a\downarrow0}a^p d_{\nabla u}(a)=0 .
\]
Section~\ref{local} proves the norm and distribution estimates.
For pointwise decay, the equivalence follows from
Corollary~\ref{cor:decay} itself. Since $|\omega|\le\sqrt2\,|\nabla u|$,
either decay condition forces $u\equiv0$.
\end{remark}

\begin{remark}[Sublinear growth at infinity]\label{rem:sublinear}
In Theorems~\ref{balls}--\ref{distribution} and their corollaries, one
may replace the condition $u(x)\to0$ in \eqref{ns} by
\[
 |u(x)|=o(|x|)\qquad (|x|\to\infty).
\]
Under the respective bounds on the vorticity, the limit
\[
 c=\lim_{R\to\infty}\frac1{|B_R|}\int_{B_R}u\dx
\]
exists. In Theorem~\ref{distribution}, the global weak $L^p$ bound
alone suffices to define $c$, and one may use $d_{u-c}$ in the
small-amplitude condition on the velocity. The finite energy
conclusions are unchanged. Each conclusion $u\equiv0$ becomes
$u\equiv c$, with vanishing normalized pressure.

The appendix proves a stronger assertion for $c\ne0$. If
\[
 \norm{\omega}_{p,\infty;B_R}=O((\log R)^\nu)
 \qquad (R\to\infty)
\]
for some $0\le\nu<\infty$, then the ball averages converge.
If their limit $c$ is nonzero, this bound alone implies $u\equiv c$.
When $c=0$, the vanishing criteria of the main theorems apply.

For criteria involving only the vorticity, even linear growth is too
large. The smooth stationary solution
\[
 u(x)=(x_1,-x_2,0),\qquad P(x)=-\tfrac12(x_1^2+x_2^2)
\]
has $\divg u=0$, $\Delta u=0$ and $(u\cdot\nabla)u=-\nabla P$.
Its vorticity vanishes identically, yet $u$ is nonconstant.
\end{remark}

For solutions of \eqref{ns}, our argument leaves open whether the
sole additional assumption
$\omega\in L^{15/8,\infty}(\R^3)$ implies $u\equiv0$.

\subsection*{Outline of the proof and the two exponents}
The local energy identity \eqref{energy} reduces the problem to
estimating the flux of $(P+|u|^2/2)u$ across an annulus. Taking
absolute values at once gives a bound that grows like $R^{1/5}$
up to logarithmic factors. We retain the sign of the flux and
truncate the Bernoulli function at a height $N$.
Proposition~\ref{one} gives an energy estimate uniform in $N$ over
a range containing approximately $(\log_2 R)/10$ dyadic heights.

Two cancellations make this estimate possible. A signed kernel
reproduces products of quadratic polynomials, so the stress estimate
\eqref{stress} depends on the error in a local quadratic approximation.
Orthogonality of that error then removes the gradient of a harmonic
cubic from the pressure term in Section~\ref{transport}. On each
velocity level $U$, we use the smoothing length $\ell$ and exponent
$\alpha$ given by
\[
 V=\M(|u|)\asymp U,\qquad \ell=U/N,\qquad
 \alpha=\frac{299}{200},\qquad 3-2\alpha=\frac1{100}>0 .
\]
Here $\M$ denotes the centered Hardy--Littlewood maximal operator.
The strict inequality $\alpha<3/2$ in Lemma~\ref{material} allows us to
sum $N^{3-2\alpha}$ over dyadic $N\le CV\sqrt G$ without a logarithmic
loss. The resulting product $VG^{3/2}$ in \eqref{sum}, with $G$ as in
\eqref{fields}, explains both exponents. Indeed,
\[
 \begin{aligned}
 \frac{1}{p^*}+\frac{3}{2p}=1
 &\ \Longleftrightarrow\ \frac{5}{2p}-\frac13=1
 \ \Longleftrightarrow\ p=\frac{15}{8},\\
 \frac{1}{q}+\frac{3}{2q}=\frac{5}{2q}
 &\ \Longrightarrow\
 \norm{VG^{3/2}}_{1,2q/5;E}
 \la\norm V_{5,q;E}\norm G_{p,q;E}^{3/2}.
 \end{aligned}
\]
The value $s=5/2$ marks the transition between two estimates in this
argument. We do not claim that it is optimal. In terms of $f_E^*$,
\[
 \begin{aligned}
 q\le s&\quad\Longrightarrow\quad L^{1,q/s}\subseteq L^1,\\
 q>s&\quad\Longrightarrow\quad
 \int_1^{|E|} f_E^*(t)\,\dd t
 \le(\log |E|)^{1-s/q}\norm f_{1,q/s;E},\qquad E=\Omega_q(R).
 \end{aligned}
\]
For $q>s$, the logarithmic factor is of the same order as the width
of $\Omega_q(R)$ in the variable $\log_2|x|$. Averaging over the
inner radius compensates for this factor in Section~\ref{ringsproof}.

On balls we select one height from the admissible dyadic set
$\mathcal N_R$. The exponents of $V$ and $G$ in $V\sqrt G$ determine
the volume $v_N$ associated with each height $N$. In particular,
\[
 \#\mathcal N_R\asymp\log R,\qquad
 \frac1{p^*}+\frac1{2p}=\frac7{15},\qquad Nv_N^{7/15}=1 .
\]
Section~\ref{choose} selects $N$ by averaging over these volumes.
Section~\ref{smallampl} first reduces the pressure and vorticity
conditions separately to the velocity condition. A sequence of small
velocity amplitudes then determines the volumes and hence the heights.
Section~\ref{comparison} compares the hypotheses on smooth
divergence-free fields.

\section{Local estimates for velocity and pressure}\label{local}
We first transfer the hypotheses on $\omega$ to the quantities
that enter the flux estimate. The operators involved are nonlocal,
so we must track the contributions from outside each ball and from
both sides of each annulus.

Write $\LL_R=\log(e+R)$ and $\av\limits_E f=|E|^{-1}\int\limits_E f$.
Unspecified spatial domains are $\R^3$, and $\norm f_r=\norm f_{L^r(\R^3)}$.
Unless otherwise indicated, the constants in $\la$ may depend on the
fixed exponents, cutoffs and solution, but are independent of the
radii, heights and smoothing lengths.
We repeatedly use
\begin{equation}\label{holder}
 \int_E |f|^a\dx
 \le \norm f_{d,\infty;E}^a\int_0^{|E|}t^{-a/d}\dt
 \la |E|^{1-a/d}\norm f_{d,h;E}^a,\qquad 0<a<d,\quad 0<h\le\infty .
\end{equation}
Rearrangement followed by H\"older's inequality with respect to
$\mathrm dt/t$ gives the product estimate
\[
 (fg)_E^*(2t)\le f_E^*(t)g_E^*(t)
 \quad\Longrightarrow\quad
 \norm{fg}_{d,h;E}\la\norm f_{d_1,h_1;E}\norm g_{d_2,h_2;E},
 \qquad
 \begin{aligned}
  1/d&=1/d_1+1/d_2,\\
  1/h&=1/h_1+1/h_2 .
 \end{aligned}
\]

\subsection{Two localization estimates}
Let $1<d<\infty$, $0<h\le\infty$ and $1/d_*=1/d-\gamma/3>0$.
Consider the following three classes of operators
\[
\begin{array}{lll}
 T\ \text{a Calder\'on--Zygmund convolution operator}
     &\gamma=0,&a=1,\\
 T=K*\,\cdot,\quad |K(z)|\la|z|^{\gamma-3}
     &0<\gamma<3/d,&a=1,\\
 T=\M_a,\quad \M_a f=(\M(|f|^a))^{1/a}
     &\gamma=0,&1\le a<d,
\end{array}
\]
where $\M$ is the centered Hardy--Littlewood maximal operator.
The usual strong-type estimates \cite{BennettSharpley,ONeil,Stein}
give, by real interpolation,
\[
 \norm{Tf}_{d_*,h;\R^3}\la\norm f_{d,h;\R^3}\qquad(0<h\le\infty).
\]
For clarity, choose $a<d_0<d<d_1$ with $1/b_i=1/d_i-\gamma/3>0$.
Split $f$ at rearrangement measure $2^k$, taking a subset of a level
set if necessary. Apply the $L^{d_0}\to L^{b_0}$ bound to the largest
values and the $L^{d_1}\to L^{b_1}$ bound to the rest. With
$c_j=2^{j/d}f^*(2^j)$, Chebyshev's inequality gives
\[
 2^{k/d_*}(Tf)^*(2^{k+1})
 \la\sum_{j<k}2^{-(k-j)(1/d_0-1/d)}c_j
    +\sum_{j\ge k}2^{-(j-k)(1/d-1/d_1)}c_j .
\]
Indeed, the $L^{d_i}$ norm on each rearrangement interval
$[2^j,2^{j+1})$ is bounded by $2^{j/d_i}f^*(2^j)$.
Since $\norm{(c_j)}_{\ell^h}\asymp\norm f_{d,h;\R^3}$, the geometric
weights give the assertion by Young's inequality for $h\ge1$ and
by $(\sum a_j)^h\le\sum a_j^h$ for $a_j\ge0$ and $0<h<1$.
For $R\ge2$ we use a common notation for the annuli in Theorem~\ref{rings},
\[
 A_R\subseteq E_q(R):=
 \begin{cases}
 A_R,&0<q\le s,\\
 \Omega_q(R),&s<q\le\infty .
 \end{cases}
\]

\begin{lemma}\label{localop}
For $f\in L^{d,h}_{\mathrm{loc}}(\R^3)$,
\begin{equation}\label{ballop}
 \norm{Tf}_{d_*,h;B_R}
 \la \norm f_{d,h;B_{4R}}+
  \sum_{j\ge2}2^{-3j/d_*}\norm f_{d,h;B_{2^{j+1}R}}
\end{equation}
whenever the right-hand side is finite. If
$\norm f_{d,h;B_R}=O(\LL_R^\nu)$ for some $\nu\ge0$, then
$\norm{Tf}_{d_*,h;B_R}=O(\LL_R^\nu)$. Under the same bound, for
every sequence $T_n\to\infty$ and every $0<\theta<1$,
\begin{equation}\label{little}
 \norm f_{d,h;B_{T_n}}=o(\LL_{T_n}^\nu)
 \quad\Longrightarrow\quad
 \norm{Tf}_{d_*,h;B_{T_n^\theta}}=o(\LL_{T_n}^\nu).
\end{equation}
On annuli, as $R\to\infty$,
\begin{equation}\label{ringop}
 \begin{aligned}
 \norm f_{d,h;E_q(R)}=O(1)&\quad\Longrightarrow\quad
     \norm{Tf}_{d_*,h;E_q(R)}=O(1),\\
 \norm f_{d,h;E_q(R)}=o(1)&\quad\Longrightarrow\quad
     \norm{Tf}_{d_*,h;E_q(R)}=o(1).
 \end{aligned}
\end{equation}
\end{lemma}

\begin{proof}
Write $m_f(r)=\norm f_{d,h;A_r}$ and $\beta=3(1/a-1/d)>0$.
For $x\in B_{r/2}$, any ball centered at $x$ that meets $A_r$ has
radius at least $r/2$. This observation for $\M_a$ and the kernel
bounds for the other operators give
\[
 |T(f\ind_{A_r})(x)|
 \la r^{\gamma-3/a}\norm f_{L^a(A_r)}
 \overset{\eqref{holder}}{\la}r^{-3/d_*}m_f(r).
\]
We sum pointwise before taking the quasi-norm. For $k\ge1$ this gives
\[
 \norm{T(f\ind_{\R^3\setminus B_{2^k R}})}_{d_*,h;B_R}
 \la R^{3/d_*}\sum_{j\ge k}(2^jR)^{-3/d_*}m_f(2^jR).
\]
Take $k=2$ and apply the global estimate to $f\ind_{B_{4R}}$ to obtain
\eqref{ballop}. To prove \eqref{little}, evaluate this bound at
$R=T_n^\theta$ and separate the terms with $2^{j+1}R\le T_n$.
Since $\LL_{2^{j+1}R}\la(1+j)\LL_R$, we obtain
\begin{align*}
 \norm{Tf}_{d_*,h;B_R}
 &\la\LL_R^\nu\left(1+\sum_{j\ge2}2^{-3j/d_*}(1+j)^\nu\right)
 \la\LL_R^\nu,\\
 \norm{Tf}_{d_*,h;B_{T_n^\theta}}
 &\la\norm f_{d,h;B_{T_n}}+
 \LL_{T_n}^\nu\sum_{2^{j+1}>T_n^{1-\theta}}
  2^{-3j/d_*}(1+j)^\nu=o(\LL_{T_n}^\nu)
\end{align*}
under the respective hypotheses.

For $E=E_q(R)=\{R<|x|<S\}$ we also need the contribution from
the inner ball. If $|x|>R$, then
\begin{align*}
 |T(f\ind_{B_{R/2}})(x)|
 &\la |x|^{\gamma-3/a}\sum_{j\ge2}\norm f_{L^a(A_{2^{-j}R})}\\
 &\la |x|^{-3/d_*-\beta}R^\beta
              \sum_{j\ge2}2^{-j\beta}m_f(2^{-j}R).
\end{align*}
Now $\norm{|x|^{-3/d_*-\beta}}_{d_*,h;\{|x|>R\}}\asymp R^{-\beta}$.
We apply the global estimate to the restriction of $f$ to
$A_{R/2}\cup E\cup A_S$ and the exterior estimate to its restriction
outside $B_{2S}$. Adding the three contributions gives
\begin{align*}
 \norm{Tf}_{d_*,h;E}
 &\la\sum_{j\ge2}2^{-j\beta}m_f(2^{-j}R)\\
 &\quad+m_f(R/2)+\norm f_{d,h;E}+m_f(S)
    +\sum_{j\ge1}2^{-3j/d_*}m_f(2^jS).
\end{align*}
In both cases of \eqref{ringop}, $f\in L^{d,h}_{\rm loc}$ controls
$m_f(r)$ for bounded $r$ and the hypothesis controls it for large $r$.
In the decay case $m_f(r)\le\norm f_{d,h;E_q(r)}\to0$ as $r\to\infty$,
so dominated convergence applies to both series.
\end{proof}

\subsection{Recovering the velocity and the pressure}
We begin with a weak bound on balls that is common to all three
theorems. Under the boundedness assumption of Theorem~\ref{rings},
summing the distribution functions over dyadic annuli gives
\[
 \norm{\omega}_{p,\infty;B_R}^p
 \le \norm{\omega}_{p,\infty;B_2}^p+
     \sum_{1\le j\le\log_2 R}\norm{\omega}_{p,\infty;A_{2^j}}^p
 \la 1+\log R.
\]
Together with the embedding $L^{p,q}\subset L^{p,\infty}$, this yields
\begin{equation}\label{weakgrowth}
 \norm{\omega}_{p,\infty;B_R}\la\LL_R^\nu,\qquad
 \nu=\begin{cases}
  1/q&\text{in Theorem~\ref{balls}},\\
  1/p&\text{in Theorem~\ref{rings}} .
 \end{cases}
\end{equation}
Theorem~\ref{distribution} corresponds to $\nu=0$. To control the
fields at all smoothing lengths, we introduce the auxiliary quantities
\begin{equation}\label{fields}
 \begin{gathered}
 r_0=937/500<p,\qquad m=3r_0/(3-r_0),\\
 V=\M(|u|),\qquad G=\M_{r_0}(|\nabla u|),\\
 H=\M(|\nabla P|)+VG,\qquad J=\M(|P|)+V^2,
 \end{gathered}
\end{equation}
\[
 \mathcal K_h(E)=\norm V_{5,h;E}+\norm G_{p,h;E}
       +\norm H_{\kappa,h/2;E}^{1/2}+\norm J_{s,h/2;E}^{1/2}.
\]

\begin{lemma}\label{fieldslemma}
Assume \eqref{ns} and \eqref{weakgrowth}. The additive constant in
$P$ can be chosen so that
\begin{equation}\label{weakfields}
 \Lambda_R:=1+\mathcal K_\infty(B_{2R})\la\LL_R^\nu
 \qquad(R\ge2).
\end{equation}
Under the growth bound of Theorem~\ref{balls},
$\mathcal K_q(B_R)\la\LL_R^{1/q}$ and, for
$T_n\to\infty$, $0<\theta<1$,
\begin{equation}\label{ballfields}
 F_q(T_n)\to0\quad\Longrightarrow\quad
 \mathcal K_q(B_{T_n^\theta})=o(\LL_{T_n}^{1/q}).
\end{equation}
On annuli, as $R\to\infty$,
\begin{equation}\label{ringfields}
 \begin{aligned}
 \norm{\omega}_{p,q;E_q(R)}=O(1)&\quad\Longrightarrow\quad
     \mathcal K_q(E_q(R))=O(1),\\
 \norm{\omega}_{p,q;E_q(R)}=o(1)&\quad\Longrightarrow\quad
     \mathcal K_q(E_q(R))=o(1).
 \end{aligned}
\end{equation}
\end{lemma}

\begin{proof}
Let $\Gamma(z)=(4\pi|z|)^{-1}$ and define the Biot--Savart operator by
\[
 \mathcal B f(x)=\int_{\R^3}\nabla\Gamma(x-y)\times f(y)\,\dd y .
\]
We use the differentiated kernel directly, since the Newtonian potential
of $\omega$ need not converge under \eqref{weakgrowth} alone.
Set $u_T=\mathcal B(\ind_{B_T}\omega)$. For $T'>T>2M\ge4$ and $k=0,1$,
\[
 \sup_{B_M}|\nabla^k(u_{T'}-u_T)|
 \la\sum_{j\ge0}(2^jT)^{-3/5-k}\LL_{2^{j+1}T}^\nu
 \la T^{-3/5-k}\LL_T^\nu ,
\]
by \eqref{holder} on dyadic annuli. Passing to the limit locally in
$-\Delta u_T=\curl(\ind_{B_T}\omega)$ and applying \eqref{ballop}, we get
\[
 u_0=\mathcal B\omega,\qquad
 \norm{u_0}_{5,\infty;B_R}\la\LL_R^\nu,\qquad
 -\Delta u_0=\curl\omega=-\Delta u .
\]
The condition at infinity determines the harmonic part. For fixed $x$
and $R>|x|$, the mean-value property gives
\[
 |u(x)-u_0(x)|
 \le\av_{B_R(x)}|u(y)|\,\dd y+
       C R^{-3/5}\LL_R^\nu\xrightarrow[R\to\infty]{}0 .
\]
Thus $u=u_0$. Write $\mathcal R_j=\partial_j(-\Delta)^{-1/2}$, and let
$\varepsilon_{ikl}$ be the alternating tensor. We sum over repeated
indices. Applying the double Riesz transform first to the truncated
data and passing to the local limit gives
\begin{align*}
 \partial_j u_i&=\varepsilon_{ikl}\mathcal R_j\mathcal R_k\omega_l,
 &\norm{\nabla u}_{p,\infty;B_R}&\la\LL_R^\nu,\\
 P_0&=\CZ(u\otimes u),\qquad \CZ(F)=\mathcal R_i\mathcal R_k F_{ik},
 &\norm{P_0}_{s,\infty;B_R}&\la\LL_R^{2\nu}.
\end{align*}

Here $P_0$ is the local limit of $\CZ(\ind_{B_T}u^{\otimes2})$.
Indeed, the tail on $B_M$ for $T>2M$ is $O(T^{-3/s}\LL_T^{2\nu})$
by the same annular estimate. Thus
$-\Delta P=-\Delta P_0=\partial_i\partial_k(u_i u_k)$.
Average the harmonic field $\nabla(P-P_0)$ against
$\eta_R=R^{-3}\eta(\cdot/R)$, with $\eta\in C_c^\infty(B_1)$ radial and
$\int\eta=1$. For fixed $x$ and $R>2|x|$, \eqref{ns} gives
\begin{align*}
 \nabla(P-P_0)(x)
 &=\big[(\Delta\eta_R)*u-\divg(\eta_R*(u\otimes u))
       -(\nabla\eta_R)*P_0\big](x),\\
 |\nabla(P-P_0)(x)|
 &\la R^{-2}\norm u_\infty+R^{-1}\norm u_\infty^2+
      R^{-4}\int_{B_{2R}}|P_0|\dx\\
 &\la R^{-2}\norm u_\infty+R^{-1}\norm u_\infty^2+
      R^{-1-3/s}\LL_R^{2\nu}=o(1).
\end{align*}
We may therefore take $P=P_0$. To differentiate the pressure formula,
insert the cutoff $\varphi_R$ from Section~\ref{preenergy}. By
\eqref{ballop} and $1/\kappa=1/5+1/p$, the cutoff error tends to zero
locally, and we obtain in distributions
\begin{align*}
 \nabla\CZ(\varphi_R u\otimes u)
 &=\CZ\big(\varphi_R\nabla(u\otimes u)\big)
   +\CZ\big((\nabla\varphi_R)u\otimes u\big),\\
 \sup_{B_{R/2}}\big|\CZ\big((\nabla\varphi_R)u\otimes u\big)\big|
 &\la R^{-4}\int_{A_R}|u|^2\dx=o(1),\\
 \nabla P&=\CZ\big(\nabla(u\otimes u)\big).
\end{align*}
All tensor transforms act componentwise on the free indices.

For $h\in\{q,\infty\}$ and $(f,g)=(|u|,|\nabla u|)$ or $(V,G)$,
\[
 \norm{f^2}_{s,h/2;E}\la \norm f_{5,h;E}^2,\qquad
 \norm{fg}_{\kappa,h/2;E}\la \norm f_{5,h;E}\norm g_{p,h;E}.
\]
Using these product bounds, we apply \eqref{ballop} and \eqref{ringop}
successively to pass from one group of fields to the next,
\[
 \omega\ \longmapsto\ (u,\nabla u)\
 \longmapsto\ (V,G,P,\nabla P)\
 \longmapsto\ (J,H).
\]
For \eqref{ballfields} we need three successive applications of
\eqref{little}. Choosing $1>\theta_1>\theta_2>\theta$ leaves room to
shrink the ball at each step,
\[
 T_n\ \longmapsto\ T_n^{\theta_1}\
 \longmapsto\ T_n^{\theta_2}\ \longmapsto\ T_n^\theta.\qedhere
\]
\end{proof}

\begin{proof}[Proof of Remark~\ref{rem:gradient}]
The implication from $\nabla u$ to $\omega$ follows from
$|\omega|\le\sqrt2\,|\nabla u|$. Conversely, write $\nabla u=T\omega$,
where $T$ is the matrix of double Riesz transforms obtained above.
Its boundedness on $L^{p,q}(\R^3)$ gives the global equivalence for
$0<q\le\infty$. On balls, Lemma~\ref{localop} preserves the growth
bound and, by \eqref{little}, for any fixed $0<\theta<1$,
\[
 F_q(T_n)\to0 \quad\Longrightarrow\quad
 \frac{\norm{\nabla u}_{p,q;B_{T_n^\theta}}}
      {(\log(T_n^\theta))^{1/q}}\to0
 \qquad (T_n\to\infty).
\]
On both families of annuli, \eqref{ringop} preserves boundedness and
decay at the original radii. For $1<r<p$, the proof of the corollary
to Theorem~\ref{rings} shows that the uniform weak $L^r(A_R)$ bound
implies $\norm{\omega}_{L^p(A_R)}\to0$. Thus \eqref{weakgrowth} and
the representation $\nabla u=T\omega$ still hold. Apply \eqref{ringop}
with $d=r$, $h=\infty$ and $E_p(R)=A_R$.

Finally, suppose $\omega\in L^{p,\infty}(\R^3)$. Split $\omega$ at
height $a>0$. By \eqref{holder} and integration of the distribution
function,
\[
 \int_{\{|\omega|>a\}}|\omega|^{3/2}\dx\la d_\omega(a)^{1/5},
 \qquad
 \int_{\{|\omega|\le a\}}|\omega|^2\dx\la a^{1/8}.
\]
Apply the $L^{3/2}$ and $L^2$ bounds for $T$ to the respective pieces.
Chebyshev's inequality at height $Ma/2$ gives, for $M>1$,
\[
 (Ma)^p d_{\nabla u}(Ma)
 \la M^{3/8}\big(a^p d_\omega(a)\big)^{1/5}+M^{-1/8}.
\]
Along a sequence $a\downarrow0$ with $a^p d_\omega(a)\to0$, the first
term tends to zero for each fixed $M$. Letting $M\to\infty$ proves
the desired zero lower limit for $\nabla u$.
\end{proof}

\subsection{The preliminary energy estimate}\label{preenergy}
From here through Section~\ref{flux} we assume \eqref{ns},
\eqref{weakgrowth} and $P=P_0$. We may take $u\not\equiv0$, so
$0<V\le\norm u_\infty$. To justify the cutoffs in Section~\ref{flux},
let $K_0\subset\R^3$ be compact. For
\[
 (f,a,d)\in\{(\nabla u,1,p),(\nabla u,r_0,p),(\nabla P,1,\kappa),(P,1,s)\},
\]
\eqref{holder} and \eqref{weakfields} give, as $\rho\to\infty$,
\[
 \sup_{x\in K_0}\left(\av_{B_\rho(x)}|f|^a\right)^{1/a}
 \la\rho^{-3/d}\LL_\rho^{2\nu}\longrightarrow0 .
\]
As $\rho\downarrow0$ the same means converge locally uniformly to $|f|$.
Continuity for intermediate radii now gives continuity of $\M_a f$,
so $G,H,J$ are locally bounded. Applying the fundamental theorem of
calculus to translates of $u$ gives
\begin{align*}
 |V(x+z)-V(x)|
 &\le \sup_{\rho>0}\av_{B_\rho(x)}|u(y+z)-u(y)|\,\mathrm dy\\
 &\le |z|\int_0^1\M(|\nabla u|)(x+tz)\dt,\\
 V&\in C^{0,1}_{\mathrm{loc}},\qquad
 |\nabla V|\le\M(|\nabla u|)\le G\quad\text{a.e.}
\end{align*}
We now turn to the energy identity. Fix $\varphi\in C_c^\infty(B_2)$
with $\ind_{B_1}\le\varphi\le1$, and put $\varphi_R=\varphi(\cdot/R)$.
For the Bernoulli function $Q=P+|u|^2/2$, taking the scalar product
of \eqref{ns} with $u$ gives
\[
 |\nabla u|^2=\tfrac12\Delta|u|^2-\divg(Qu).
\]
Integration against $\varphi_R$ yields
\begin{equation}\label{energy}
 \int\varphi_R|\nabla u|^2\dx
 =\int Q u\cdot\nabla\varphi_R\dx+
    \tfrac12\int|u|^2\Delta\varphi_R\dx .
\end{equation}
By \eqref{holder} and \eqref{weakfields},
\begin{align*}
 R^{-1}\int_{A_R}|Qu|\dx
 &\la R^{-1}|A_R|^{1-1/s-1/5}\Lambda_R^3
 \la R^{1/5}\Lambda_R^3,\\
 R^{-2}\int_{A_R}|u|^2\dx
 &\la R^{-2}|A_R|^{1-2/5}\Lambda_R^2
 \la R^{-1/5}\Lambda_R^2 .
\end{align*}
The second term in \eqref{energy} tends to zero. The first gives only
\begin{equation}\label{prelim}
 D(R):=\int_{B_R}|\nabla u|^2\dx\la R^{1/5}\LL_R^{3\nu}.
\end{equation}

\section{Quadratic approximation and a signed kernel}\label{quad}
The growth bound \eqref{prelim} suffices for the integrations by
parts below. To improve it we need to control the error introduced
by smoothing the nonlinear term in \eqref{ns}. We use a positive
kernel $K$ to measure the error of a quadratic approximation and a
signed kernel $L$ to preserve the quadratic polynomial and its square.

\subsubsection*{Kernels}
Let $K(z)=c_K(1+|z|^2)^{-6}$, $\int K=1$, and
$K_\ell(z)=\ell^{-3}K(z/\ell)$, with the same convention for other
kernels. For radial $\eta\in C_c^\infty(B_1)$ with $\int\eta=1$,
choose $0<\sigma_1<\sigma_2<\sigma_3\le1$ and set
\[
 L=\sum_{i=1}^3 c_i\eta_{\sigma_i},\qquad
 \sum_{i=1}^3 c_i\sigma_i^{2k}=\ind_{\{k=0\}}\quad (k=0,1,2).
\]
The distinct radii give an invertible Vandermonde system. Radial
symmetry then yields
\[
 \int L=1,\qquad \int z^\beta L(z)\dz=0\quad (1\le|\beta|\le4),
 \qquad L_\ell*F=F\quad(\deg F\le4).
\]
For fixed $\ell>0$ put
\[
 w=L_\ell*u,\qquad B=L_\ell*P+\tfrac12|w|^2,\qquad
 T=L_\ell*(u\otimes u)-w\otimes w .
\]

\subsubsection*{Weighted projection}
Let $\mathcal P_2=\{F\colon\R^3\to\R^3:\deg F\le2,\ \divg F=0\}$
be the space of divergence-free vector polynomials of degree at most
two. We measure the error of the best approximation at scale $\ell$ by
\[
 S=S_\ell(x)=\frac12\min_{F\in\mathcal P_2}
 \int K_\ell(z)|u(x+z)-F(z)|^2\dz .
\]
The unique minimizer $F=F_{x,\ell}$ and its residual
$W(z)=u(x+z)-F(z)$ satisfy
\begin{equation}\label{orth}
 \int K_\ell W\cdot D\dz=0\quad(D\in\mathcal P_2),\qquad
 \int K_\ell |W|^2\dz=2S .
\end{equation}
For the smoothed fields and the residual we have
\begin{equation}\label{elementary}
 \begin{aligned}
 |w|&\la V,& |w-u|&\la\ell G,& |B|&\la J,& |B-Q|&\la\ell H,\\
 |\nabla w|&\la\min(G,V/\ell),&
 |\Delta w|&\la G/\ell,& S&\la\ell^2G^2,&
 |\nabla S|&\la S/\ell .
 \end{aligned}
\end{equation}
The cancellation in the stress gives the sharper bound
\begin{equation}\label{stress}
 |\divg T|\la G\sqrt S .
\end{equation}

\begin{proof}
We first prove \eqref{elementary}. Write $u_r=\av\limits_{B_r}u(x+z)\dz$.
The Sobolev--Poincar\'e inequality and a telescoping sum give
\begin{align*}
 \left(\av_{B_r}|u(x+z)-u_r|^m\dz\right)^{1/m}
 &\la r\left(\av_{B_r}|\nabla u(x+z)|^{r_0}\dz\right)^{1/r_0}
 \le rG(x),\\
 |u_r-u(x)|&\le\sum_{j\ge0}|u_{2^{-j}r}-u_{2^{-j-1}r}|
 \la\sum_{j\ge0}2^{-j}rG(x).
\end{align*}
Applying the same argument to $P$ with the $L^1$ Poincar\'e
inequality gives the corresponding pressure estimate. We obtain
\begin{equation}\label{center}
 \begin{aligned}
 \left(\av_{B_r}|u(x+z)-u(x)|^m\dz\right)^{1/m}&\la rG(x),\\
 \av_{B_r}|P(x+z)-P(x)|\dz&\la r\M(|\nabla P|)(x).
 \end{aligned}
\end{equation}
Since $|L_\ell|+\ell|\nabla L_\ell|\la\ell^{-3}\ind_{B_\ell}$,
\begin{align*}
 |w|+\ell|\nabla w|&\la V,&
 |\nabla w|+\ell|\Delta w|&\la G,\\
 |w-u|&\la\ell G,& |B|&\la \M(|P|)+V^2=J.
\end{align*}
\[
 |B-Q|\le |L_\ell*P-P|+\tfrac12(|w|+|u|)|w-u|
 \la\ell H .
\]
To bound $S$, use the constant competitor $F\equiv u(x)$ in the
minimum and apply \eqref{center} on successive balls. Since $m>2$,
\begin{align*}
 2S&\le\int K_\ell(z)|u(x+z)-u(x)|^2\dz\\
 &\la\sum_{j\ge0}2^{-9j}\av_{B_{2^j\ell}}|u(x+z)-u(x)|^2\dz
 \la\ell^2G^2\sum_{j\ge0}2^{-7j}.
\end{align*}
To differentiate the minimum, keep the spatial variable $y$ fixed.
The projection formula makes $\widetilde F_x(y)=F_{x,\ell}(y-x)$ smooth
in $x$, with $\partial_{x_j}\widetilde F_x\in\mathcal P_2$. Thus
\eqref{orth} cancels the derivative of the minimizer, leaving
\[
 \nabla S=-\tfrac12\int(\nabla K_\ell)(z)|W(z)|^2\dz,\qquad
 |\nabla K_\ell|\la \ell^{-1}K_\ell
 \quad\Longrightarrow\quad |\nabla S|\la S/\ell .
\]

For \eqref{stress}, fix the minimizing polynomial at $x$ and separate
its increment from the residual. Set
\[
 A(z)=F(z)-F(0),\quad
 Z(z)=W(z)-\int L_\ell(-y)W(y)\,\dd y,\quad
 [f]_{2,\ell}=\avgN{\ell}{f(z)}.
\]
Then $u(x+z)-w(x)=A(z)+Z(z)$ and $K_\ell\gtrsim\ell^{-3}$ on $B_\ell$.
Consequently,
\begin{align*}
 [Z]_{2,\ell}+|w(x)-F(0)|&\la[W]_{2,\ell}\la\sqrt S,\\
 [A]_{2,\ell}&\le [u(x+\cdot)-u(x)]_{2,\ell}
      +|u(x)-w(x)|+[Z]_{2,\ell}\la\ell G .
\end{align*}
The moment conditions for $L$ and $A(0)=0$ give
\[
 \int(\partial_j L_\ell)(-z) A(z)^{\otimes2}\dz
 =\partial_j(L_\ell*A^{\otimes2})(0)
 =\partial_j(A^{\otimes2})(0)=0 .
\]
Since $\int \partial_jL_\ell=0$ and
$\partial_jw=(\partial_jL_\ell)*u$, differentiation of $T$ gives
\[
 \partial_jT(x)=\int(\partial_jL_\ell)(-z)
       [u(x+z)-w(x)]^{\otimes2}\dz .
\]
We now substitute $u(x+z)-w(x)=A(z)+Z(z)$ and use the preceding
cancellation. This gives
\begin{align*}
 \partial_jT(x)
 &=\int(\partial_jL_\ell)(-z)
       \big[(A+Z)^{\otimes2}-A^{\otimes2}\big](z)\dz,\\
 |\nabla T(x)|
 &\la\ell^{-1}\big([A]_{2,\ell}[Z]_{2,\ell}+[Z]_{2,\ell}^2\big)
 \la\ell^{-1}(\ell G\sqrt S+S)\la G\sqrt S .
 \qedhere
\end{align*}
\end{proof}

\section{A one-sided estimate for the material derivative}\label{transport}
The cutoff used in Section~\ref{flux} varies with $S_\ell$ only on
the set $1\le\ell^2 S_\ell\le2$. There the coefficient of
$w\cdot\nabla S_\ell$ has a fixed sign, so an upper bound suffices.
The essential point is to obtain an exponent strictly below $3/2$.

\begin{lemma}\label{material}
For $\alpha=299/200$,
\begin{equation}\label{mat}
 1\le\ell^2S_\ell(x)\le2
 \quad\Longrightarrow\quad
 \frac{w(x)\cdot\nabla S_\ell(x)}{S_\ell(x)}
 \le C\ell^{-2}(\ell^2G(x))^\alpha .
\end{equation}
\end{lemma}

\begin{proof}
\textit{Scaling.} Fix $x$ and $\ell$ in the range of \eqref{mat}.
Translate $x$ to the origin and rescale to unit length by setting
\[
 \begin{gathered}
 \widetilde u(z)=\ell u(x+\ell z),\qquad \Pi(z)=\ell^2P(x+\ell z),\qquad
 v=\ell w(x),\qquad A=\ell^2G(x),\\
 \mathcal S(y)=\ell^2S_\ell(x+\ell y)
  =\tfrac12\min_{D\in\mathcal P_2}\int K(z)|\widetilde u(y+z)-D(z)|^2\dz .
 \end{gathered}
\]
Write the minimizer at $y=0$ in terms of its constant, linear and
quadratic parts, with $\mathsf B$ symmetric. Set
\[
 F=c+\mathsf{L} z+\mathsf{B}[z,z],\qquad W=\widetilde u-F,\qquad
 D_*=\int K|\nabla W|^2\dz,\qquad
 \langle f\rangle=\int K W\cdot f\dz .
\]
By \eqref{elementary}, \eqref{orth} and \eqref{ns},
\begin{align*}
 1\le\mathcal S(0)&=\tfrac12\int K|W|^2\dz\le2,\qquad
 \mathcal S(0)\la A^2,\qquad A\gtrsim1,\\
 \langle D\rangle&=0\quad(D\in\mathcal P_2),\qquad
 \frac{v\cdot\nabla\mathcal S(0)}{\mathcal S(0)}
 =\ell^2\frac{w(x)\cdot\nabla S_\ell(x)}{S_\ell(x)} .
\end{align*}
Using the formula for $\nabla S$ in Section~\ref{quad}, integrate by
parts in $z$. Since $(v\cdot\nabla)F\in\mathcal P_2$, orthogonality
and the rescaled equation give
\begin{equation}\label{identity}
 v\cdot\nabla\mathcal S(0)
 =\langle(v\cdot\nabla)\widetilde u\rangle
 =\langle\Delta \widetilde u\rangle-\langle((\widetilde u-v)\cdot\nabla)\widetilde u+\nabla\Pi\rangle .
\end{equation}
The integrals in \eqref{identity} converge absolutely. Indeed, for
fixed $x,\ell$ and large $r$, the rescaled equation, \eqref{holder}
and \eqref{weakfields} give
\[
 \int_{A_r}\big(|\nabla\Pi|+|\Delta\widetilde u|
       +(|\widetilde u|+|v|)\,|\nabla\widetilde u|\big)\dz
 \la_{x,\ell} r^{4/5}\LL_r^{2\nu}+r^{7/5}\LL_r^\nu .
\]
Here $3(1-1/\kappa)=4/5$ for the pressure gradient and the product
$|\widetilde u|\,|\nabla\widetilde u|$, while $3(1-1/p)=7/5$ for
$|v|\,|\nabla\widetilde u|$. Since $K|W|=O_{x,\ell}(r^{-10})$ on
$A_r$, the weighted integrals are summable over dyadic shells.
Moreover, \eqref{prelim}, \eqref{holder} and \eqref{weakfields} give
\[
 \int_{B_{2r}}|\nabla W|^2\dz=O_{x,\ell}(r^5),\qquad
 \int_{B_{2r}}|\Pi|\dz=O_{x,\ell}(r^{9/5}\LL_r^{2\nu})
 \qquad (r\to\infty).
\]
Thus $D_*<\infty$. We insert $\varphi_r(z)$ in all integrations by parts.
For the diffusion term, two integrations by parts give
\[
 \int\varphi_r K W\cdot\Delta W\dz
 =-\int\varphi_r K|\nabla W|^2\dz
   +\tfrac12\int\Delta(\varphi_r K)|W|^2\dz .
\]
On $A_r$, $K+r|\nabla K|\la r^{-12}$,
$r|\nabla\varphi_r|+r^2|\Delta\varphi_r|\la1$ and
$|W|+|F|=O_{x,\ell}(r^2)$. Hence
\[
 \left|\int(2\nabla\varphi_r\cdot\nabla K+K\Delta\varphi_r)|W|^2\dz\right|
 \la r^{-14}\int_{A_r}|W|^2\dz=O_{x,\ell}(r^{-7}) .
\]
The convection cutoff errors are $O_{x,\ell}(r^{-4})$.
The pressure polynomials $Q_F$ and $T_0$ constructed below have
degrees at most four and three, respectively. On $A_r$ we thus have
$|Q_F|+|T_0|=O_{x,\ell}(r^4)$. Since
$K|W||\nabla\varphi_r|=O_{x,\ell}(r^{-11})$ there,
\begin{align*}
 \left|\int_{A_r} K W\cdot\nabla\varphi_r\,(\Pi-Q_F-T_0)\dz\right|
 &\la_{x,\ell} r^{-11}\left(\int_{A_r}|\Pi|\dz+r^7\right)\\
 &\la_{x,\ell} r^{-11}\big(r^{9/5}\LL_r^{2\nu}+r^7\big)
 =O_{x,\ell}(r^{-4}) .
\end{align*}
We retain the term $-D_*$ to control the cubic terms.

\subsubsection*{Polynomial coefficients}
We estimate $F$ on dyadic balls. The reference radius $\rho_*$
is chosen so that the bound on $d_{j_*}$ from the weighted residual
is of order $A$. For $j\ge0$ put
\[
 \begin{gathered}
 \lambda=7,\quad \rho_j=2^j,\quad
 \rho_*=\rho_{j_*}\asymp\max(1,A)^{2/\lambda},\quad
 \gamma_j=1+\rho_j/\rho_*,\\
 B'_j=B_{4\rho_j},\qquad
 |f|_{a,j}=\left(\av_{B'_j}|f|^a\right)^{1/a},\qquad
 d_j=\rho_j^{-1}|W|_{2,j}.
 \end{gathered}
\]
By $K(z)\asymp(1+|z|)^{-5-\lambda}$, \eqref{center} and \eqref{elementary},
\begin{align*}
 \sum_{j\ge0}\rho_j^{-\lambda}d_j^2
 &\asymp\int |W(z)|^2
       \sum_{4\rho_j>|z|}\rho_j^{-5-\lambda}\dz
 \la\mathcal S(0)\la1,\qquad d_j\la\rho_j^{\lambda/2},\\
 |\widetilde u-v|_{m,j}
 &\le |\widetilde u-\widetilde u(0)|_{m,j}+|\widetilde u(0)-v|\la \rho_j A .
\end{align*}
At the reference radius we have $\rho_*^{\lambda/2}\asymp A$.
Equivalence of norms on $\mathcal P_2$ after dilation, together with
polynomial reproduction by $L$, now gives
\begin{align*}
 \rho_*|\mathsf{L}|+\rho_*^2|\mathsf{B}|
 &\la |F-v|_{2,j_*}
 \le |\widetilde u-v|_{2,j_*}+\rho_*d_{j_*}\la\rho_* A,\\
 |v-c|&=\left|\int L(-z)W(z)\dz\right|\la\mathcal S(0)^{1/2}\la1 .
\end{align*}
These coefficient bounds control the growth of $F$ on every ball.
Combining them with $W=\widetilde u-F$ yields
\begin{align}
 \rho_j^{-1}\big(|W|_{m,j}+\sup_{B'_j}|F-v|\big)
     &\la A \gamma_j,\label{poly}\\
 f_j:=d_j^2+A \gamma_j d_j
     &\la\begin{cases}
         A\rho_j^{\lambda/2},&j\le j_*,\\
         A^2(\rho_j/\rho_*)^2,&j>j_*
       \end{cases}
       \ \la A^2(\rho_j/\rho_*)^2,\label{fj}\\
 \sum_{j\ge0}\rho_j^{-\lambda}\gamma_j d_j^2
     &\la 1+A^2\sum_{j>j_*}\rho_j^{-\lambda}(\rho_j/\rho_*)^3
       \la 1.\label{weight}
\end{align}
For \eqref{fj} we use $\lambda/2>2$ on the inner balls.
For \eqref{weight} we use the weighted $L^2$ bound up to $j_*$
and sum the geometric tail beyond $j_*$.

\subsubsection*{Diffusion and convection}
Since $\Delta F$ is constant and $|\Delta K|\la K$,
\[
 \langle\Delta \widetilde u\rangle
 =\langle\Delta W\rangle
 =-D_*+\tfrac12\int\Delta K\,|W|^2\dz\le-D_*+C .
\]
Set $b=F-v$. The term $(b\cdot\nabla)F$ need not be divergence-free.
To use \eqref{orth}, we first add a polynomial pressure gradient.
Since $\divg F=0$ and $\nabla b=\nabla F$, we have
\[
 \divg((b\cdot\nabla)F)=\partial_i F_k\,\partial_k F_i
   =\sum_{d=0}^2 p_d .
\]
Here $p_d$ is homogeneous of degree $d$. The bounds
$|\mathsf L|\la A$ and $|\mathsf B|\la A/\rho_*$ give
$|p_d(z)|\la A^2(|z|/\rho_*)^d$. The identity
$\Delta(|z|^2p_d)=(4d+6)p_d+|z|^2\Delta p_d$ shows that
\[
 Q_F=-\sum_{d=0}^2\frac{|z|^2p_d-|z|^4\Delta p_d/20}{4d+6}
 \quad\text{satisfies}\quad
 \Delta Q_F=-\divg((b\cdot\nabla)F).
\]
The homogeneous components of this corrected vector field are
divergence-free. Thus $(b\cdot\nabla)F+\nabla Q_F=P_{\le2}+P_3$,
where $P_{\le2}\in\mathcal P_2$ and $|P_3(z)|\la|\mathsf{B}|^2|z|^3$.
By \eqref{orth}, only $P_3$ contributes to the integral, so
\[
 |\langle(b\cdot\nabla)F+\nabla Q_F\rangle|
 =|\langle P_3\rangle|
 \la|\mathsf{B}|^2\mathcal S(0)^{1/2}
       \left(\int K|z|^6\dz\right)^{1/2}\la A^2/\rho_*^2.
\]
We estimate the terms containing $W$ on the shells
$\Sigma_0=B_1$ and $\Sigma_j=B_{\rho_j}\setminus B_{\rho_{j-1}}$
for $j\ge1$. Set $Z_j=\rho_j^{-\lambda}|W/\rho_j|_{3,j}^3$.
On $\Sigma_j$ we have
\[
 K+\rho_j|\nabla K|\la\rho_j^{-5-\lambda},\qquad
 |\nabla F|+\rho_j^{-1}|b|\la A \gamma_j .
\]
Using $\divg b=\divg W=0$ and \eqref{weight},
\begin{align*}
 |\langle(W\cdot\nabla)F\rangle|+|\langle(b\cdot\nabla)W\rangle|
 &\le\int |W|^2\big(K|\nabla F|+\tfrac12|b\cdot\nabla K|\big)\dz\\
 &\la A\sum_j \rho_j^{-\lambda} \gamma_j d_j^2\la A,\\
 |\langle(W\cdot\nabla)W\rangle|
 &=\tfrac12\left|\int|W|^2 W\cdot\nabla K\dz\right|
 \la\sum_j Z_j .
\end{align*}

\subsubsection*{One harmonic polynomial for all radii}
It remains to estimate the pressure $\Pi-Q_F$. Orthogonality holds
for the full weighted integral, so we need a single polynomial
that works on every shell. To construct it, separate the pressure
induced by the residual on $B'_j$ from its harmonic remainder. Set
\begin{align*}
 \mathcal F&=(\widetilde u-v)^{\otimes2}-b^{\otimes2}
    =b\otimes W+W\otimes b+W^{\otimes2},\\
 \Pi_j&=\CZ(\ind_{B'_j}\mathcal F),\qquad
 \mathfrak h_j=\Pi-Q_F-\Pi_j,\qquad T_j(z)=\sum_{d=0}^3
        \frac{\nabla^d\mathfrak h_j(0)[z^{\otimes d}]}{d!}.
\end{align*}
Since $v$ is constant and $\divg\widetilde u=0$,
\[
 \partial_i\partial_k\big[(\widetilde u_i-v_i)(\widetilde u_k-v_k)\big]
 =\partial_i\partial_k(\widetilde u_i\widetilde u_k)=-\Delta\Pi .
\]
Together with the equation for $Q_F$ and the definition of $f_j$, this gives
\[
 |\mathcal F|_{1,j}\la\rho_j^2 f_j,\qquad
 \Delta \mathfrak h_j=-\divg\divg\mathcal F-\Delta\Pi_j=0\quad\text{in } B'_j.
\]
Thus $T_j$ is the harmonic Taylor polynomial of $\mathfrak h_j$ through degree
three. We claim that $T_0$ approximates every $\mathfrak h_j$ with the bound
\begin{equation}\label{far}
 \sup_{B_{\rho_j}}|\mathfrak h_j-T_0|\la\rho_j^4 A^2/\rho_*^2 .
\end{equation}
We first estimate fourth derivatives. For $R_0=4\max(\rho_j,\rho_*)$,
write $\mathfrak h_j=I_1+I_2+I_3$, where
\begin{align*}
 I_1&=\Pi-\CZ(\ind_{B_{R_0}}(\widetilde u-v)^{\otimes2}),\\
 I_2&=\CZ(\ind_{B_{R_0}}b^{\otimes2})-Q_F,\\
 I_3&=\CZ(\ind_{\{4\rho_j<|z|<R_0\}}\mathcal F).
\end{align*}
The same double-divergence identity implies that, for $T>R_0$,
$Y_T=\Pi-\CZ(\ind_{B_T}(\widetilde u-v)^{\otimes2})$ is harmonic in $B_T$.
Interior estimates and the $L^2$ boundedness of $\CZ$ give
\[
 \sup_{B_{T/2}}|\nabla^4Y_T|
 \la T^{-4}\left[\left(\av_{B_T}|\Pi|^2\right)^{1/2}
                   +\norm{\widetilde u-v}_\infty^2\right]\longrightarrow0 ,
\]
where the root mean square of $\Pi$ is $O_{x,\ell}(T^{-3/s}\LL_T^{2\nu})$
by \eqref{holder} and \eqref{weakfields}. Off the origin the kernel
$K_{\CZ}$ of $\CZ$ satisfies
$|\nabla^d K_{\CZ}(z)|\la |z|^{-3-d}$ for $0\le d\le4$.
Differentiate the exterior integral in
$I_1=Y_T+\CZ(\ind_{B_T\setminus B_{R_0}}(\widetilde u-v)^{\otimes2})$
and let $T\to\infty$. Summing over dyadic shells gives
\[
 \sup_{B_{\rho_j}}|\nabla^4 I_1|
 \la\sum_{\substack{r=2^k R_0\\k\ge0}}r^{-4}\av_{B_{2r}}|\widetilde u-v|^2
 \la A^2 R_0^{-2}.
\]
For $I_2$, we use harmonicity in $B_{R_0}$, the $L^2$ bound for $\CZ$
and the coefficient bounds for $Q_F$ obtained above. This yields
\begin{align*}
 \sup_{B_{\rho_j}}|\nabla^4 I_2|
 &\la R_0^{-4}\left(\av_{B_{R_0}}|I_2|^2\right)^{1/2}\\
 &\la R_0^{-4}\sup_{B_{R_0}}\big(|b|^2+|Q_F|\big)
 \la A^2/\rho_*^2.
\end{align*}
The remaining term $I_3$ vanishes for $j\ge j_*$. For $j<j_*$ its
data are supported on the shells $B'_k\setminus B'_{k-1}$ with
$j<k\le j_*$. For $x\in B_{\rho_j}$ and $y$ in such a shell,
$|x-y|\asymp\rho_k$. Thus the contribution of one shell to a derivative
of order $0\le d\le4$ is bounded by
\[
 C\rho_k^{-3-d}\int_{B'_k}|\mathcal F(y)|\,\dd y
 \la \rho_k^{2-d}f_k .
\]
At $d=4$ the uniform estimate in \eqref{fj} gives $CA^2/\rho_*^2$
per shell, introducing a factor of $j_*-j$ in the sum. The inner
estimate in \eqref{fj} avoids this loss. Since
$\lambda/2-2=3/2>0$ and $\rho_*^{\lambda/2}\asymp A$,
\[
 \sup_{B_{\rho_j}}|\nabla^4 I_3|
 \la\sum_{k=j+1}^{j_*}\rho_k^{-2}f_k
 \la A\sum_{k=j+1}^{j_*}\rho_k^{\lambda/2-2}
 \la A^2/\rho_*^2 .
\]
The fourth derivatives control the Taylor remainder $\mathfrak h_j-T_j$.
To compare $T_j$ with $T_0$, we only need derivatives of order
$0\le d\le3$ at the origin, where the same shell estimate applies to
$\mathfrak h_j-\mathfrak h_0=-\CZ(\ind_{B'_j\setminus B'_0}\mathcal F)$.
Now the uniform bound $f_k\la A^2(\rho_k/\rho_*)^2$ in \eqref{fj}
gives a geometric sum with exponent $4-d>0$. We obtain
\begin{align*}
 \sup_{B_{\rho_j}}|\mathfrak h_j-T_j|
 &\la \rho_j^4\sup_{B_{\rho_j}}|\nabla^4 \mathfrak h_j|
 \la \rho_j^4 A^2/\rho_*^2,\\
 |\nabla^d(\mathfrak h_j-\mathfrak h_0)(0)|
 &\la\sum_{k=1}^j\rho_k^{2-d}f_k
 \la (A^2/\rho_*^2)\rho_j^{4-d}
 \qquad(0\le d\le3),\\
 \sup_{B_{\rho_j}}|T_j-T_0|
 &\la\sum_{d=0}^3\rho_j^d|\nabla^d(\mathfrak h_j-\mathfrak h_0)(0)|
 \la \rho_j^4 A^2/\rho_*^2 .
\end{align*}
Adding the bounds for $\mathfrak h_j-T_j$ and $T_j-T_0$ proves \eqref{far}.

\subsubsection*{Pressure integral}
Harmonicity gives $\nabla T_0\in\mathcal P_2$. By \eqref{orth}
and $\divg W=0$, we can subtract $T_0$ and integrate by parts
before splitting into shells. Thus
\[
 \langle\nabla(\Pi-Q_F)\rangle
 =-\sum_j\int_{\Sigma_j} W\cdot\nabla K\,(\Pi_j+\mathfrak h_j-T_0)\dz .
\]
Write $\Pi_j=\Pi_j^{(1)}+\Pi_j^{(2)}$ with
$\Pi_j^{(2)}=\CZ(\ind_{B'_j}W^{\otimes2})$. Applying $\CZ$ in
$L^2$ to the mixed terms and in $L^{3/2}$ to $W^{\otimes2}$ gives
\[
 |\Pi_j^{(1)}|_{2,j}\la A \gamma_j\rho_j^2d_j,\qquad
 |\Pi_j^{(2)}|_{3/2,j}\la |W|_{3,j}^2.
\]
Combining these estimates with \eqref{far} and
$\rho_j^3\sup\limits_{\Sigma_j}|\nabla K|\la\rho_j^{-3-\lambda}$ yields
\begin{align*}
 \int_{\Sigma_j}|W||\nabla K||\mathfrak h_j-T_0|\dz
 &\la (A^2/\rho_*^2)\rho_j^{2-\lambda}d_j,\\
 \int_{\Sigma_j}|W||\nabla K|\big(|\Pi_j^{(1)}|+|\Pi_j^{(2)}|\big)\dz
 &\la A\rho_j^{-\lambda} \gamma_j d_j^2+Z_j .
\end{align*}
The series $\sum\limits_j\rho_j^{2-\lambda}d_j$ converges since it is bounded
by $C\sum\limits_j\rho_j^{2-\lambda/2}$. Using \eqref{weight} for the mixed
terms and returning to \eqref{identity}, we obtain
\begin{equation}\label{preabsorb}
 v\cdot\nabla\mathcal S(0)
 \le -D_*+C\left(1+A+A^2/\rho_*^2+\sum_j Z_j\right).
\end{equation}

\subsubsection*{Cubic terms}
It remains to bound $\sum\limits_j Z_j$. On the outer shells,
\eqref{poly} suffices, giving
\[
 \sum_{j>j_*}Z_j
 \la A^3\sum_{j>j_*}\rho_j^{-\lambda}(\rho_j/\rho_*)^3
 \la A^3\rho_*^{-\lambda}\la A .
\]
For $j\le j_*$, put $g=m/(m-2)=2811/1685$. Interpolation between
$L^2$ and $L^m$ yields
\[
 Z_j\le\rho_j^{-\lambda}d_j^{3-g}|W/\rho_j|_{m,j}^g
 \la A^g\rho_j^{-\lambda(g-1)/2}.
\]
This estimate is summable in $j$, but $g>3/2$. To reduce the power of
$A$ we derive a second estimate involving $D_*$. Sobolev's inequality
and $K\gtrsim\rho_j^{-5-\lambda}$ on $B'_j$ give
\begin{align*}
 |W/\rho_j|_{6,j}
 &\la d_j+|\nabla W|_{2,j}
 \la d_j+D_*^{1/2}\rho_j^{1+\lambda/2},\\
 Z_j&\le\rho_j^{-\lambda}d_j^{3/2}|W/\rho_j|_{6,j}^{3/2}
 \la \rho_j^{-\lambda}d_j^3+D_*^{3/4}\rho_j^{(3+\lambda)/2}.
\end{align*}
For $j\le j_*$ we have $d_j\la A$, so \eqref{weight} controls the
sum of $\rho_j^{-\lambda}d_j^3$ by $CA$. To combine the two bounds
for $Z_j$, use $\min(a,b+c)\le b+a^{1-\mu}c^\mu$ with $0<\mu<1$.
Taking the first bound with weight $1-\mu$ and the term containing
$D_*$ with weight $\mu$ gives
\[
 A^{g(1-\mu)}D_*^{3\mu/4}\rho_j^{-\eta},\qquad
 \eta=\tfrac12\big[\lambda(g-1)-\mu(3+\lambda g)\big].
\]
Geometric summation requires $\eta>0$. After Young's inequality
the exponent of $A$ is $a_*=g(1-\mu)/(1-3\mu/4)$, which must be
less than $\alpha=299/200$. Together these requirements are equivalent to
\[
 \frac{g-\alpha}{g-3\alpha/4}<\mu<
 \frac{\lambda(g-1)}{3+\lambda g}.
\]
The choice $\mu=317/1000$ lies in this interval and gives
\[
 \eta=\frac{10489}{842500}>0,\qquad
 a_*=\frac{7679652}{5137565},\qquad
 \alpha-a_*=\frac{40307}{205502600}>0 .
\]
Consequently,
\begin{align*}
 \sum_{j\le j_*}Z_j
 &\la A\sum_{j\le j_*}\rho_j^{-\lambda}d_j^2
   +A^{g(1-\mu)}D_*^{3\mu/4}\sum_{j\le j_*}\rho_j^{-\eta}\\
 &\le C A+\eps D_*+C_\eps A^{a_*}.
\end{align*}
Inserting the inner and outer sums into \eqref{preabsorb}, we choose
$\eps$ small enough to absorb the $D_*$ term. Since $A\gtrsim1$,
$A^2/\rho_*^2\asymp A^{2-4/\lambda}$ and $2-4/\lambda=10/7<\alpha$,
\[
 v\cdot\nabla\mathcal S(0)
 \le-\tfrac12 D_*+C\big(1+A+A^{10/7}+A^{a_*}\big)\la A^\alpha .
\]
Since $\mathcal S(0)\ge1$, rescaling gives \eqref{mat}.
\end{proof}

\section{The Bernoulli flux at one height}\label{flux}
We return to the flux in \eqref{energy}. At a given height $N$,
the smoothing length should be comparable to $V/N$. To keep it
constant when differentiating each term, we partition the range of
$V$ into dyadic levels $U$. Choose $0\le\psi\in C_c^\infty((1/2,2))$
with $\sum\limits_{U\in2^\Z}\psi(t/U)=1$ for $t>0$. For $0<N\le1$ put
\[
 \psi_U=\psi(V/U),\qquad \ell=U/N,\qquad
 \sum_U\psi_U=1,\qquad \sum_U\nabla\psi_U=0\quad\text{a.e.}
\]
Since $0<V\le\norm u_\infty$ and $|\nabla V|\le G$ a.e.,
\[
 \#\{U:x\in\supp\psi_U\}\le 3,\qquad
 V\asymp U,\quad |\nabla\psi_U|\la G/V,\quad
 \ell\asymp V/N\quad\text{on }\supp\psi_U .
\]
In each summand we evaluate $w,B,S$ at $\ell=U/N$.
We truncate $B$ and cut off the region where the quadratic approximation
has a large residual. Choose smooth functions $\beta,\chi$ satisfying
\[
 \beta(t)=t\ (|t|\le1),\quad \beta'(t)=0\ (|t|\ge2),\qquad
 \chi'\le0,\quad \chi|_{[0,1]}=1,\quad\chi|_{[2,\infty)}=0.
\]
For $\beta_N(t)=N\beta(t/N)$ and $c_0\ge\norm\beta_\infty$ define
\begin{align*}
 Y&=\ell^2 S,\qquad \Phi=\chi(Y)(\beta_N(B)+c_0N)-c_0N,\\
 I_N&=\sum_U\int\psi_U\Phi w\cdot\nabla\varphi_R\dx,\qquad X=V\sqrt G,\\
 \mathcal A_N&=G\min(N,X^2/N)+G\min(N,VH/N)\\
 &\quad+N^{3-2\alpha}V^{2\alpha-2}G^\alpha\ind_{\{N\le C_X X\}},
 \qquad \alpha=299/200 .
\end{align*}
Fix $C_X$ large enough for the cutoffs involving both $X$ and $J$ below. The shift $c_0N$ makes
the coefficient of $w\cdot\nabla Y$ in $-w\cdot\nabla\Phi$ nonnegative.
This is what allows us to use the one-sided bound \eqref{mat}.

\begin{proposition}\label{one}
Assume \eqref{ns} and \eqref{weakgrowth}, and normalize the pressure
by $P=P_0$. Let $\Lambda_R$ be as in \eqref{weakfields}.
Then for every $R\ge2$ and $R^{-1/5}\le N\le R^{-1/10}$,
\begin{equation}\label{onebound}
 D(R)\le C\Lambda_R^5 R^{-1/80}
       +C\int_{B_{2R}}\mathcal A_N\dx ,
\end{equation}
where $C$ is independent of $R$ and $N$.
\end{proposition}

\begin{proof}
\textit{Boundary flux.}
We estimate the error in replacing the flux in \eqref{energy} by $I_N$.
On $\supp\psi_U$, \eqref{elementary} gives
\begin{align*}
 Y&\la\ell^4G^2\la (X/N)^4,\qquad \ell\la N^{-1},\\
 |Qu-Bw|&\le |Q||u-w|+|Q-B||w|\la N^{-1}(JG+VH),\\
 |B-\beta_N(B)|&\la J\ind_{\{N\le C_X J\}},\qquad
 |\beta_N(B)-\Phi|\la N\ind_{\{N\le C_X X\}}.
\end{align*}
Set $E_Z=A_R\cap\{N\le C_X Z\}$ for $Z=J,X$. By \eqref{weakfields},
\begin{align*}
 \norm{JG+VH}_{15/14,\infty;A_R}
 +\norm{JV}_{5/3,\infty;A_R}&\la\Lambda_R^3,
 & |E_J|&\la(\Lambda_R^2/N)^{5/2},\\
 \norm X_{15/7,\infty;A_R}&\la\Lambda_R^{3/2},
 & |E_X|&\la(\Lambda_R^{3/2}/N)^{15/7}.
\end{align*}
The errors from smoothing and from the two cutoffs are thus bounded
separately by \eqref{holder}, giving
\begin{align*}
 \left|\int Qu\cdot\nabla\varphi_R\dx-I_N\right|
 &\la\frac1{RN}\int_{A_R}(JG+VH)\dx
       +\frac1R\int_{E_J}JV\dx+\frac NR\int_{E_X}V\dx\\
 &\la\frac{\Lambda_R^3|A_R|^{1/15}}{RN}
    +\frac{\Lambda_R^3|E_J|^{2/5}}R+\frac{N\Lambda_R|E_X|^{4/5}}R\\
 &\la\frac{\Lambda_R^3}{NR^{4/5}}+
      \frac{\Lambda_R^5}{RN}+\frac{\Lambda_R^{25/7}}{RN^{5/7}}
      \la\Lambda_R^5 R^{-3/5}.
\end{align*}
The last inequality uses $N\ge R^{-1/5}$ and $\Lambda_R\ge1$.
Including the Laplacian term in \eqref{energy}, we obtain
\[
 D(R)\le I_N+C\big(\Lambda_R^2R^{-1/5}+\Lambda_R^5R^{-3/5}\big)
      \le I_N+C\Lambda_R^5 R^{-1/5}.
\]

\subsubsection*{Cancellation across velocity levels}
Integrate by parts using $\divg w=0$. Since $\beta_N(Q)u$ is independent
of $U$, we may subtract it in the term containing $\nabla\psi_U$
by the identity $\sum\limits_U\nabla\psi_U=0$. Thus
\[
 I_N=-\sum_U\int\varphi_R\nabla\psi_U\cdot(\Phi w-\beta_N(Q)u)\dx
     -\sum_U\int\varphi_R\psi_U w\cdot\nabla\Phi\dx .
\]
The partition is locally finite and locally Lipschitz. On $\supp\psi_U$,
\begin{align*}
 |\Phi-\beta_N(Q)|&\la\min(N,\ell H)+N\ind_{\{N\le C_X X\}},\\
 |\nabla\psi_U|\,|\Phi w-\beta_N(Q)u|
 &\la \frac GV\big(V|\Phi-\beta_N(Q)|+N\min(V,\ell G)\big)\\
 &\la\mathcal A_N+G\min(N,G),
\end{align*}
since $N\ind_{\{N\le C_X X\}}\la\min(N,X^2/N)$.
The upper bound $N\le R^{-1/10}$ now makes the last error small.
Applying the layer-cake formula to $t\mapsto t\min(N,t)$ and using
$d_{G,B_{2R}}(t)\le(\Lambda_R/t)^p$, we obtain
\begin{equation}\label{small}
 \begin{aligned}
 \int_{B_{2R}}G\min(N,G)\dx
 &=2\int_0^N t\,d_{G,B_{2R}}(t)\dt+N\int_N^\infty d_{G,B_{2R}}(t)\dt\\
 &\la\Lambda_R^p N^{2-p}\le\Lambda_R^p R^{-1/80},
 \qquad 2-p=\tfrac18 .
 \end{aligned}
\end{equation}

\subsubsection*{Transport and stress}
We next estimate the term in which the derivative falls on $\Phi$.
Set $a=\chi(Y)\beta_N'(B)$ and $b=-(\beta_N(B)+c_0N)\chi'(Y)$. Then
\begin{align*}
 -w\cdot\nabla\Phi
 &=-a\,w\cdot\nabla B+b\,w\cdot\nabla Y,\\
 |a|&\la\ind_{\{Y\le2\}},\qquad 0\le b\la N\ind_{\{1\le Y\le2\}} .
\end{align*}
Since $b\ge0$ and $w\cdot\nabla Y=Y(w\cdot\nabla S)/S$ on
$\supp b$, \eqref{mat} gives
\[
 b\,w\cdot\nabla Y
 \le CN\ell^{-2}(\ell^2G)^\alpha\ind_{\{N\le C_X X\}}
 \la N^{3-2\alpha}V^{2\alpha-2}G^\alpha\ind_{\{N\le C_X X\}} .
\]
For the term involving $\nabla B$, convolve \eqref{ns} with $L_\ell$,
take the scalar product with $w$ and apply \eqref{stress}. This gives
\begin{align*}
 -\Delta w+(w\cdot\nabla)w+\nabla(L_\ell*P)&=-\divg T,\\
 -a\,w\cdot\nabla B&=-a\,w\cdot\Delta w+a\,w\cdot\divg T,\\
 |a\,w\cdot\divg T|&\la VG\sqrt S\,\ind_{\{Y\le2\}}\\
 &\la VG\min(\ell G,\ell^{-1})\la G\min(X^2/N,N).
\end{align*}

\subsubsection*{Viscosity}
Only $-a\,w\cdot\Delta w$ remains. We integrate by parts where
$\nabla B$ is controlled at scale $N/\ell$ and use a direct bound
elsewhere. For a sufficiently large constant $C_{\rm maj}$, set
\[
 H_\ell=C_{\rm maj}\big(K_\ell*|\nabla P|
        +(K_\ell*|u|)(K_\ell*|\nabla u|)\big),\qquad
 \zeta=\chi(\ell H_\ell/N).
\]
On $\supp\psi_U$, $|L_\ell|+\ell|\nabla K_\ell|\la K_\ell$ gives
\begin{align*}
 |\nabla B|&\le H_\ell\la H,\qquad
 |\nabla H_\ell|\la H_\ell/\ell,\\
 |a(1-\zeta)w\cdot\Delta w|
 &\la (VG/\ell)\ind_{\{N^2\le CVH\}}
 \la G\min(N,VH/N).
\end{align*}
For the part supported where $\ell H_\ell\le2N$, write
$\xi_U=\varphi_R\psi_U a\zeta$. Integration by parts yields
\[
 -\int \xi_U w\cdot\Delta w\dx
 =\int \xi_U|\nabla w|^2\dx
   +\frac12\int\nabla \xi_U\cdot\nabla|w|^2\dx .
\]
On $\supp\psi_U$, \eqref{elementary} gives $|\nabla w|\la\min(G,N)$ and
\begin{align*}
 |\nabla w|^2+|\nabla\psi_U|\,|w|\,|\nabla w|
 &\la G\min(G,N),\\
 VG|\nabla(\chi(Y))|&\la (VG/\ell)Y\ind_{\{1\le Y\le2\}}
 \la NG\ind_{\{N\le C_X X\}},\\
 VG|\nabla\zeta|&\la (VG/\ell)\ind_{\{1\le \ell H_\ell/N\le2\}}
 \la NG\ind_{\{N^2\le CVH\}},\\
 VG\zeta|\beta_N''(B)|\,|\nabla B|
 &\la (VG/N)\min(H,N/\ell)\la G\min(VH/N,N).
\end{align*}
It follows that $VG|\nabla(a\zeta)|\la\mathcal A_N$.
The derivative of the spatial cutoff contributes at most
\[
 \sum_U\int\psi_U|\nabla\varphi_R|\,|w|\,|\nabla w|\dx
 \la R^{-1}\int_{A_R}VG\dx\la\Lambda_R^2 R^{-1/5}.
\]
Summing over the velocity levels using bounded overlap and \eqref{small}
gives
\[
 \begin{aligned}
 D(R)&\le I_N+C\Lambda_R^5 R^{-1/5}\\
 &\le C\int_{B_{2R}}\mathcal A_N\dx
     +C\big(\Lambda_R^p R^{-1/80}+\Lambda_R^5 R^{-1/5}\big).
 \end{aligned}
\]
Since $\Lambda_R\ge1$ and $p<5$, this proves \eqref{onebound}.
\end{proof}

\section{Choosing a height on balls}\label{choose}
We now use the freedom to choose $N$ in Proposition~\ref{one}.
On a ball, a single height suffices if it controls all three terms
of $\mathcal A_N$. For $R\ge32$ the admissible dyadic heights form
the set
\[
 \mathcal N_R=2^\Z\cap[R^{-1/5},R^{-1/10}],\qquad
 \#\mathcal N_R=\tfrac1{10}\log_2 R+O(1).
\]

\begin{lemma}\label{select}
Let $R\ge32$, $|E|<\infty$, $0<q\le\infty$ and
\[
 b=\frac{\mathcal K_q(E)}{(\log R)^{1/q}},\qquad
 e_0=3-2\alpha=\frac1{100},\qquad
 \mu_0=3\alpha-2=\frac{497}{200}.
\]
If $b<\infty$, then
\begin{equation}\label{selected}
 \min_{N\in\mathcal N_R}\int_E\mathcal A_N\dx
 \la \mathcal P(b),\qquad
 \mathcal P(b)=b+b^{\mu_0}+b^4+b^{\mu_0+3}.
\end{equation}
\end{lemma}

\begin{proof}
\textit{Selection.} The factor $X=V\sqrt G$ has reciprocal exponent
$1/5+1/(2p)=7/15$. We therefore associate to each height $N$ the
volume $v_N$ satisfying $Nv_N^{7/15}=1$. Put
\[
 g(t)=t^{8/15}G_E^*(t),\quad w_0(t)=t^{1/5}V_E^*(t),\quad
 h(t)=t^{11/15}H_E^*(t),\quad v_N=N^{-15/7},\quad\eps=10^{-3}.
\]
For $q<\infty$, let $\rho(t)=g(t)^q+w_0(t)^q+h(t)^{q/2}$.
The definition of $b$ controls the integral of $\rho$, while the
spacing $|\log v_{2N}-\log v_N|=(15/7)\log2$ controls the overlap of
the weights centered at $\log v_N$. More precisely,
\begin{align*}
 \int_0^\infty\rho(t)\frac{\dd t}{t}
 &=\norm G_{p,q;E}^q+\norm V_{5,q;E}^q+\norm H_{\kappa,q/2;E}^{q/2}
 \la b^q\log R,\\
 \sup_{t>0}\sum_{N\in\mathcal N_R}e^{-q\eps|\log(t/v_N)|}
 &\le 2\sum_{j\ge0}2^{-15q\eps j/7}<\infty .
\end{align*}
Averaging over $\mathcal N_R$ cancels the factor $\log R$.
Thus some $N\in\mathcal N_R$, with $v=v_N$, satisfies
\begin{align*}
 \int_0^\infty e^{-q\eps|\log(t/v)|}\rho(t)\frac{\dd t}{t}
 &\le\frac1{\#\mathcal N_R}
 \int_0^\infty\sum_{N'\in\mathcal N_R} e^{-q\eps|\log(t/v_{N'})|}
        \rho(t)\frac{\dd t}{t}
 \la b^q .
\end{align*}
To pass from an integral bound to a pointwise bound, use the
monotonicity of $G_E^*,V_E^*,H_E^*$ on $[vz/2,vz]$. For each $z>0$,
\[
 e^{-q\eps|\log z|}\rho(vz)
 \la\int_{vz/2}^{vz}e^{-q\eps|\log(t/v)|}\rho(t)\frac{\dd t}{t}
 \la b^q .
\]
The same choice of $v$ therefore gives
\begin{equation}\label{envelope}
 g(vz)+w_0(vz)+h(vz)^{1/2}\la b\,e^{\eps|\log z|}.
\end{equation}
For $q=\infty$ the weak bounds give \eqref{envelope} directly for
every $N\in\mathcal N_R$.

\smallskip
\noindent\textit{Rearrangement.}
Write $\mathcal A_N=\Psi_N(G,V,H)$. Since $\Psi_N$ is nondecreasing
in each argument, we can estimate the rearrangement of $\mathcal A_N$
by excluding three superlevel sets. Indeed,
\begin{align*}
 \left|\bigcup_{f\in\{G,V,H\}}\{x\in E:f(x)>f_E^*(t)\}\right|
 &\le3t,\\
 (\mathcal A_N)_E^*(3t)
 &\le \Psi_N\big(G_E^*(t),V_E^*(t),H_E^*(t)\big).
\end{align*}
Write $(G_t,V_t,H_t)=(G_E^*(t),V_E^*(t),H_E^*(t))$. For $t<v$
we bound the indicator by one. For $t\ge v$ we gain decay by using
$\ind_{\{N\le C_X V_t\sqrt{G_t}\}}\la V_t^2G_t/N^2$. This gives
\[
 \Psi_N(G_t,V_t,H_t)\la
 \begin{cases}
 NG_t+N^{e_0}V_t^{2\alpha-2}G_t^\alpha & t<v,\\
 N^{-1}(V_t^2G_t^2+G_t V_t H_t)+N^{e_0-2}V_t^{2\alpha}G_t^{\alpha+1}
 & t\ge v .
 \end{cases}
\]
With $t=vz$, the Jacobian cancels the remaining powers of $v$ in
each term by the identities
\[
 Nv^{7/15}=1,\qquad
 1-\frac{2\alpha-2}{5}-\frac{\alpha}{p}=\frac{7e_0}{15},\qquad
 1-\frac{2\alpha}{5}-\frac{\alpha+1}{p}=\frac{7(e_0-2)}{15}.
\]
Substitution of \eqref{envelope} now gives
\begin{align*}
 \int_E\mathcal A_N\dx
 &=3v\int_0^\infty(\mathcal A_N)_E^*(3vz)\dz\\
 &\la\int_0^1\big(bz^{7/15-\eps}
             +b^{\mu_0}z^{7e_0/15-\mu_0\eps}\big)\frac{\dd z}{z}\\
 &\quad+\int_1^\infty\big(b^4z^{-7/15+4\eps}
             +b^{\mu_0+3}z^{7(e_0-2)/15+(\mu_0+3)\eps}\big)\frac{\dd z}{z}
 \la\mathcal P(b),
\end{align*}
since
\[
 0<7e_0/15-\mu_0\eps<7/15-\eps,\qquad
 7(e_0-2)/15+(\mu_0+3)\eps<-7/15+4\eps<0 .
 \qedhere
\]
\end{proof}

\begin{proof}[Proof of Theorem~\ref{balls}]
Apply Lemma~\ref{select} on $E=B_{2R}$. By \eqref{weakfields},
$\Lambda_R^5 R^{-1/80}\la\LL_R^{5\nu}R^{-1/80}=o(1)$ independently
of $N$. Taking the minimum in \eqref{onebound} and applying
Lemma~\ref{fieldslemma} gives
\begin{align*}
 b_R&=\frac{\mathcal K_q(B_{2R})}{(\log R)^{1/q}}=O(1),\\
 D(R)&\le o(1)+C\min_{N\in\mathcal N_R}\int_{B_{2R}}\mathcal A_N\dx
       \le o(1)+C\mathcal P(b_R)=O(1).
\end{align*}
Thus the Dirichlet integral is finite. Section~\ref{equality} proves
the equality in \eqref{finite}. Now suppose $F_q(T_n)\to0$ along
$T_n\to\infty$. Choose $2R_n=T_n^{1/2}$ so that \eqref{ballfields}
applies on the entire ball of integration. Then
\[
 \mathcal K_q(B_{2R_n})=o((\log T_n)^{1/q})
 \quad\Longrightarrow\quad b_{R_n}\to0
 \quad\Longrightarrow\quad D(R_n)\to0 .
\]
Since $D$ is nondecreasing, $D(r)=0$ for every fixed $r>0$.
Hence $u$ is constant, and the condition at infinity gives $u\equiv0$.
\end{proof}

\section{Summing the heights on annuli}\label{ringsproof}
The height selected on one annulus may depend on its radius.
To obtain a bound over the whole ball, we sum the errors over all
admissible heights on each annulus. We then integrate in the radius
and average the resulting bound over the heights.

\begin{proof}[Proof of Theorem~\ref{rings}]
We parametrize the inner radius by $2^\tau$. For $\tau\ge1$ set
\[
 \delta=(1-s/q)_+,\qquad
 E(\tau)=E_q(2^\tau)=\{x:2^\tau<|x|<2^{\tau+\tau^\delta}\},
 \qquad b(\tau)=\mathcal K_q(E(\tau)).
\]
In both cases \eqref{ringfields} gives $\sup\limits_{\tau\ge1}b(\tau)<\infty$
under the respective boundedness hypothesis.

\smallskip
\noindent\textit{Dyadic summation.}
For an upper bound we may extend the sums to all dyadic $N>0$.
For $Z>0$ and $e_0=3-2\alpha>0$ we have
\begin{align*}
 \sum_N\min(N,Z^2/N)
 &=\sum_{N\le Z}N+Z^2\sum_{N>Z}N^{-1}\la Z,\\
 V^{2\alpha-2}G^\alpha\sum_{N\le C_X X}N^{e_0}
 &\la V^{2\alpha-2}G^\alpha(V\sqrt G)^{e_0}=VG^{3/2}.
\end{align*}
Taking $Z=X$ and $Z=\sqrt{VH}$ gives
\begin{equation}\label{sum}
 \mathcal T_R:=\sum_{N\in\mathcal N_R}\mathcal A_N
 \la VG^{3/2}+G\sqrt{VH}=:\mathcal D .
\end{equation}
Both products have Lorentz indices $1$ and $q/s$, since
\[
 \frac15+\frac{3}{2p}=\frac1p+\frac1{10}+\frac1{2\kappa}=1,
 \qquad \frac1q+\frac{3}{2q}
 =\frac1q+\frac1{2q}+\frac12\cdot\frac2q=\frac{s}{q}.
\]
On $E=E(\tau)$ we therefore have
\begin{equation}\label{lor}
 \begin{aligned}
 \norm{\mathcal D}_{1,q/s;E}
 &\la\norm V_{5,q;E}\norm G_{p,q;E}^{3/2}
 +\norm G_{p,q;E}\norm V_{5,q;E}^{1/2}
                       \norm H_{\kappa,q/2;E}^{1/2}\\
 &\la b(\tau)^{5/2}.
 \end{aligned}
\end{equation}

\smallskip
\noindent\textit{Case (i), $0<q\le5/2$.}
Here $E=A_{2^\tau}$ and $q/s\le1$, so $L^{1,q/s}$ embeds into $L^1$.
Consequently,
\[
 \int_E \mathcal T_R\dx\la \norm{\mathcal D}_{1,1;E}
 \la\norm{\mathcal D}_{1,q/s;E}\la b(\tau)^s .
\]

\smallskip
\noindent\textit{Case (ii), $5/2<q\le\infty$.}
Here $E=\Omega_q(2^\tau)$, $\delta=1-s/q$ and
$\log |E|\la \tau+\tau^\delta\le2\tau$.
We first integrate over $1<t<|E|$. H\"older's inequality with
respect to $\dd t/t$ gives
\begin{align*}
 \int_1^{|E|}(\mathcal T_R)_E^*(t)\dt
 &\la \norm{t\,\mathcal D_E^*(t)}_{L^{q/s}((1,|E|),\,\dd t/t)}
       (\log |E|)^{1-s/q}\\
 &\la\tau^\delta b(\tau)^s.
\end{align*}
On $0<t<1$ the measure $\dd t/t$ has infinite mass. We retain the
upper cutoff $N\le R^{-1/10}$ in the sum to obtain an integrable
power of $t$. Set
\[
 Y_0=V^{2\alpha-2}G^\alpha,\qquad
 \frac1d=\frac{2\alpha-2}{5}+\frac\alpha p=1-\frac{7e_0}{15}<1 .
\]
The bound on $b(\tau)$ gives
$\norm G_{p,\infty;E}+\norm{Y_0}_{d,\infty;E}\la 1$ uniformly in
$\tau$. Summing over the dyadic heights gives
\[
 \mathcal T_R\la G\sum_{N\le R^{-1/10}}N+
 Y_0\sum_{N\le R^{-1/10}}N^{e_0}
 \la R^{-1/10}G+R^{-e_0/10}Y_0 .
\]
Using $(f+g)_E^*(2t)\le f_E^*(t)+g_E^*(t)$ and the two weak
bounds, we obtain
\[
 \int_0^1(\mathcal T_R)_E^*(t)\dt
 \la R^{-1/10}\int_0^1t^{-1/p}\dt
      +R^{-e_0/10}\int_0^1t^{-1/d}\dt\la R^{-e_0/10}.
\]
Combining the two ranges of $t$ and recalling that $\delta=0$
in case~\textup{(i)}, we obtain in both cases
\begin{equation}\label{onering}
 \int_{E(\tau)} \mathcal T_R\dx\la \tau^\delta b(\tau)^s+R^{-e_0/10}.
\end{equation}

\smallskip
\noindent\textit{Integration in the logarithmic radius.}
In the variable $y=\log_2|x|$, the annulus $E(\tau)$ corresponds
to an interval of length $\tau^\delta$. Weighting by its reciprocal
cancels the factor $\tau^\delta$ in \eqref{onering}. We check that
each point in the required range receives a uniformly positive weight.
Fix $T\ge1$ and write $\tau_R=\log_2(2R)>2T$. For $2T\le y\le \tau_R$,
\[
 y-\tfrac12y^\delta<\tau<y
 \quad\Longrightarrow\quad
 \tau\ge y/2\ge T,\qquad \tau^\delta\ge y^\delta/2>y-\tau .
\]
Hence
\[
 \int_T^{\tau_R}\ind_{\{\tau<y<\tau+\tau^\delta\}}
            \frac{\dd\tau}{\tau^\delta}
 \ge\int_{y-y^\delta/2}^{y}\frac{\dd\tau}{y^\delta}=\frac12 .
\]
Substituting $y=\log_2|x|$, we apply Tonelli's theorem and
\eqref{onering} to obtain
\begin{align*}
 \int_{B_{2R}\setminus B_{2^{2T}}}\mathcal T_R\dx
 &\le2\int_T^{\tau_R}\left(\int_{E(\tau)} \mathcal T_R\dx\right)
                     \frac{\dd\tau}{\tau^\delta}\\
 &\la \tau_R\left(\sup_{\tau\ge T}b(\tau)^s+R^{-e_0/10}\right).
\end{align*}
On the inner ball, the estimate
$\mathcal T_R\la R^{-1/10}G+R^{-e_0/10}V^{2\alpha-2}G^\alpha$
holds for every $q$. Local boundedness gives, for fixed $T$,
\[
 \int_{B_{2^{2T}}}\mathcal T_R\dx\le C_T R^{-e_0/10}\le C_T .
\]
Since $\#\mathcal N_R\asymp \tau_R$, averaging \eqref{onebound} removes
the factor $\tau_R$. We first let $R\to\infty$ with $T$ fixed, so the
contribution from the inner ball tends to zero. Explicitly,
\begin{align*}
 D(R)&\le C\Lambda_R^5R^{-1/80}
         +\frac{C}{\#\mathcal N_R}\int_{B_{2R}}\mathcal T_R\dx\\
 &\le o(1)+C\left(\frac{C_T}{\tau_R}+\sup_{\tau\ge T}b(\tau)^s+R^{-e_0/10}\right),\\
 D(\infty)&:=\lim_{R\to\infty}D(R)\le C\sup_{\tau\ge T}b(\tau)^s
 \qquad(T\ge1).
\end{align*}
Taking $T=1$ proves finiteness. Under the decay hypothesis we can
now let $T\to\infty$. By \eqref{ringfields} and \eqref{ns},
\[
 \norm{\omega}_{p,q;E_q(R)}\to0
 \quad\Longrightarrow\quad \lim_{T\to\infty}\sup_{\tau\ge T}b(\tau)=0
 \quad\Longrightarrow\quad D(\infty)=0
 \quad\Longrightarrow\quad u\equiv0 .
 \qedhere
\]
\end{proof}

\subsection{Equality of the Dirichlet integral and the enstrophy}\label{equality}
To complete the proofs of Theorems~\ref{balls} and~\ref{rings},
we verify the identity in \eqref{finite}. In both cases
$\nabla u\in L^2$. Integration by parts using $\divg u=0$, followed
by \eqref{holder} and \eqref{weakfields}, gives
\begin{align*}
 \left|\int\varphi_R\big(|\nabla u|^2-|\omega|^2\big)\dx\right|
 &=\left|\int\varphi_R\,\partial_i u_j\,\partial_j u_i\dx\right|
 =\left|\int(\partial_i\varphi_R)u_j\,\partial_j u_i\dx\right|\\
 &\la R^{-1}\norm u_{L^2(A_R)}\norm{\nabla u}_{L^2(A_R)}\\
 &\la R^{-1}|A_R|^{1/2-1/5}\norm V_{5,\infty;A_R}\norm{\nabla u}_2\\
 &\la R^{-1/10}\LL_R^\nu\norm{\nabla u}_2\longrightarrow0 .
\end{align*}
Since $|\omega|^2\le2|\nabla u|^2\in L^1$, dominated convergence
gives \eqref{finite}.

\section{Distribution functions at small amplitudes}\label{smallampl}
Under the global weak bound we choose a height from the distribution
of $u$. We show first that the pressure condition and the vorticity
condition in Theorem~\ref{distribution} each imply the velocity condition.
We then use only the velocity condition to estimate the flux.

\begin{proof}[Proof of Theorem~\ref{distribution}]
Apply Lemma~\ref{fieldslemma} with $q=\infty$ and let the balls
increase to $\R^3$. Since $\nu=0$, we obtain
\begin{equation}\label{globalfields}
 \norm V_{5,\infty;\R^3}+\norm G_{p,\infty;\R^3}
 +\norm H_{\kappa,\infty;\R^3}+\norm P_{5/2,\infty;\R^3}<\infty .
\end{equation}
The normalization of $P$ is unique since the only constant in
$L^{5/2,\infty}(\R^3)$ is zero. Our first goal is to establish
\begin{equation}\label{velocitydist}
 \liminf_{a\downarrow0}a^5 d_u(a)=0 .
\end{equation}

\subsubsection*{Pressure}
The sign of the Bernoulli function relates the pressure levels to
the velocity levels. To determine this sign, recall that
$Q=P+|u|^2/2\in L^{5/2,\infty}$ and test
$\Delta Q-u\cdot\nabla Q=|\omega|^2$ with $\varphi_R Q_+$.
By incompressibility and \eqref{holder},
\begin{align*}
 \int\varphi_R\big(|\nabla Q_+|^2+Q_+|\omega|^2\big)\dx
 &=\frac12\int Q_+^2(\Delta\varphi_R+u\cdot\nabla\varphi_R)\dx\\
 &\la(R^{-2}+R^{-1}\norm u_\infty)R^{3/5}
 \norm Q_{5/2,\infty;\R^3}^2\to0 .
\end{align*}
It follows that $Q_+$ is constant and hence zero. The pressure
condition therefore implies \eqref{velocitydist} by the inequalities
\[
 P\le-\tfrac12|u|^2,\qquad
 (2b)^{5/2}d_u(\sqrt{2b})\le 2^{5/2}b^{5/2}d_P(b).
\]

\subsubsection*{Vorticity}
We split the vorticity at height $a>0$ and estimate the two pieces
on opposite sides of the exponent $p$. Put $D_a=1+d_\omega(a)$,
$\omega_>=\omega\ind_{\{|\omega|>a\}}$ and
$\omega_\le=\omega-\omega_>$. By \eqref{holder} and the weak bound,
\begin{align*}
 \norm{\omega_>}_{3/2}&\la D_a^{2/3-1/p}=D_a^{2/15},&
 \norm{\omega_\le}_2^2&\le2\int_0^a t\,d_\omega(t)\,\dd t
 \la a^{2-p}=a^{1/8}.
\end{align*}
By Section~\ref{local}, $u=\mathcal B\omega$. The Biot--Savart
operator maps $L^{3/2}$ to $L^3$ and $L^2$ to $L^6$.
Applying Chebyshev's inequality to each piece at level $t/2$ gives
\begin{align*}
 t^5d_u(t)
 &\la t^2\norm{\mathcal B\omega_>}_3^3
       +t^{-1}\norm{\mathcal B\omega_\le}_6^6
 \la t^2D_a^{2/5}+t^{-1}a^{3/8}.
\end{align*}
Balancing the two terms gives $t_a=a^{1/8}D_a^{-2/15}$. Along any
sequence $a\downarrow0$ for which $a^p d_\omega(a)\to0$, we have
\[
 t_a\to0,\qquad t_a^5 d_u(t_a)
 \la a^{1/4}D_a^{2/15}=(a^pD_a)^{2/15}\to0,
\]
which gives \eqref{velocitydist}.

\subsubsection*{Velocity and the choice of height}
Choose $b_j\downarrow0$ with $b_j^5d_u(b_j)\to0$. We need a volume
$v_j$ such that $d_u(b_j)=o(v_j)$ and $v_j=o(b_j^{-5})$. Since
$1+d_u(b_j)=o(b_j^{-5})$, we take the geometric mean of
$1+d_u(b_j)$ and $b_j^{-5}$. The relation $Nv^{7/15}=1$ from
Section~\ref{choose} then fixes the height. More explicitly,
\begin{equation}\label{volumescale}
 v_j=\big(b_j^{-5}(1+d_u(b_j))\big)^{1/2},\qquad
 N_j=v_j^{-7/15},\qquad R_j=N_j^{-5}.
\end{equation}
Then $v_j\to\infty$, $v_j^{1/5}b_j\to0$ and $d_u(b_j)/v_j\to0$.
To pass from $u$ to $V$ we separate the part of $|u|$ above $b_j$.
The weak $(1,1)$ bound for $\M$ and \eqref{holder} give
\begin{align*}
 V&\le b_j+\M(|u|\ind_{\{|u|>b_j\}}),\\
 V^*(t)&\le b_j+\frac Ct\int_{\{|u|>b_j\}}|u|\dx
 \le b_j+\frac Ct\norm u_{5,\infty;\R^3}\,d_u(b_j)^{4/5}.
\end{align*}
We rescale the three rearrangements at the common volume $v_j$.
For $z>0$, put
\[
 g_j(z)=v_j^{8/15}G^*(v_jz),\quad
 w_j(z)=v_j^{1/5}V^*(v_jz),\quad
 h_j(z)=v_j^{11/15}H^*(v_jz).
\]
The preceding estimate and \eqref{globalfields} imply
\begin{equation}\label{profiles}
 \begin{aligned}
 w_j(z)&\le v_j^{1/5}b_j+Cz^{-1}(d_u(b_j)/v_j)^{4/5}\to0,\\
 g_j(z)&\la z^{-8/15},\qquad
 w_j(z)\la z^{-1/5},\qquad h_j(z)\la z^{-11/15}.
 \end{aligned}
\end{equation}

\subsubsection*{Passage to the limit}
Write $\mathcal A_N=\Psi_N(G,V,H)$ as in Section~\ref{choose}.
The rearrangement argument there applies on $\R^3$. Indeed,
$\mathcal A_N\le 2NG+N^{3-2\alpha}V^{2\alpha-2}G^\alpha$,
and the two terms belong respectively to $L^{p,\infty}$ and
$L^{1500/1493,\infty}$ by \eqref{globalfields}. Hence all positive
superlevel sets have finite measure.
Writing $(g,w,h)=(g_j(z),w_j(z),h_j(z))$ and using $N_jv_j^{7/15}=1$,
we obtain
\begin{align*}
 v_j(\mathcal A_{N_j})^*(3v_jz)
 &\le v_j\Psi_{N_j}(v_j^{-8/15}g,v_j^{-1/5}w,v_j^{-11/15}h)\\
 &=g\min(1,w^2g)+g\min(1,wh)
    +w^{2\alpha-2}g^\alpha\ind_{\{1\le C_X w\sqrt g\}} .
\end{align*}
For fixed $z>0$, the factors $g_j(z)$ and $h_j(z)$ remain bounded.
Every term tends to zero with $w_j(z)$ since $\alpha>1$. To obtain
an integrable majorant for $z\ge1$, use
$\ind_{\{1\le C_X w\sqrt g\}}\le C_X^2w^2g$. By \eqref{profiles},
\begin{align*}
 v_j(\mathcal A_{N_j})^*(3v_jz)
 &\la\begin{cases}
 g+w^{2\alpha-2}g^\alpha,&0<z<1,\\
 w^2g^2+gwh+w^{2\alpha}g^{\alpha+1},&z\ge1
 \end{cases}\\
 &\la\begin{cases}
 z^{-1+7/1500},&0<z<1,\\
 z^{-22/15},&z\ge1,
 \end{cases}
 \qquad \frac7{1500}=\frac7{15}(3-2\alpha)>0 .
\end{align*}
Both powers are integrable on their respective intervals. We may
therefore apply dominated convergence in the estimate from
Proposition~\ref{one} with $N_j=R_j^{-1/5}$. Since $\Lambda_{R_j}=O(1)$,
\[
 \begin{aligned}
 D(R_j)&\le C R_j^{-1/80}+C\int_{\R^3}\mathcal A_{N_j}\dx\\
 &= C R_j^{-1/80}+3C\int_0^\infty v_j(\mathcal A_{N_j})^*(3v_jz)\dz
 \longrightarrow0 .
 \end{aligned}
\]
Hence $\nabla u=0$. By \eqref{ns} and the normalization of the pressure,
$u\equiv0$ and $P\equiv0$.
\end{proof}

\section{Comparison of the criteria}\label{comparison}
We compare the hypotheses on smooth divergence-free fields that
vanish at infinity. These examples distinguish the function space
conditions. They need not solve \eqref{ns} and do not establish
sharpness within the class of stationary solutions.

\subsubsection*{The weighted annular velocity norm}
To illustrate the role of the factor $R^{1/15}$ in the estimate of
Seregin and Wang, consider the smooth divergence-free field
\[
 v(x)=(1+|x|^2)^{-13/16}(-x_2,x_1,0).
\]
For $|x|\ge1$ we have $|v(x)|\la |x|^{-5/8}$ and
$|\nabla v(x)|\la |x|^{-13/8}$. Thus $v\in L^5(\R^3)$ and
$\curl v\in L^{15/8}(\R^3)$. On the cone $x_1^2+x_2^2\ge |x|^2/2$,
we also have $|v(x)|\gtrsim |x|^{-5/8}$ for $|x|\ge1$. Hence
\[
 R^{1/15}\norm v_{L^5(A_R)}
 \asymp R^{1/15+3/5-5/8}=R^{1/24}\longrightarrow\infty .
\]

\subsubsection*{Boundedness and decay}
For $q=p$ the ball and annular norms are related by
\[
 I(R):=\norm{\omega}_{p,p;B_R}^p,\qquad
 F_p(R)^p=\frac{I(R)}{\log R},\qquad
 \norm{\omega}_{p,p;A_R}^p=I(2R)-I(R).
\]
The last identity uses the additivity of the integral and generally
fails when $q\ne p$. To see why a bound on $F_q$ need not imply
decay, consider
\[
 v(x)=(1+|x|^2)^{-4/5}(-x_2,x_1,0),\qquad
 \divg v=0,\qquad v(x)\to0\quad (|x|\to\infty).
\]
Direct differentiation gives
\begin{align*}
 (\curl v)_3&=(1+|x|^2)^{-4/5}
 \left(2-\frac{8(x_1^2+x_2^2)}{5(1+|x|^2)}\right)
 \ge\frac25(1+|x|^2)^{-4/5},\\
 |\curl v|&\le\sqrt2\,|\nabla v|\la(1+|x|)^{-8/5},\qquad
 \int_{\R^3}|\nabla v|^2\dx\la\int_0^\infty\frac{r^2\,\dd r}{(1+r)^{16/5}}<\infty .
\end{align*}
In particular, $|\curl v(x)|\asymp (1+|x|)^{-8/5}$. Rearranging this
radial bound gives, for $R\ge2$ and $0<q\le\infty$,
\begin{align*}
 (\curl v)^*_{B_R}(t)&\asymp(1+t)^{-1/p}\qquad(0<t<|B_R|),\\
 \norm{\curl v}_{p,q;B_R}
 &\asymp\left\|\left(\frac{t}{1+t}\right)^{1/p}
       \right\|_{L^q((0,|B_R|),\,\dd t/t)}
 \asymp(\log R)^{1/q},\\
 \norm{\curl v}_{p,q;A_R}&\asymp R^{-8/5}|A_R|^{1/p}\asymp1 .
\end{align*}
Thus the normalized ball norm and the norm on $A_R$ are both
comparable to one. For the expanding annuli in
Theorem~\ref{rings}\,\textup{(ii)}, the dependence on the outer radius
matters. If $E=\{R<|x|<S\}$ with $R\ge2$ and $S\ge2R$, then
\[
 (\curl v)^*_E(t)\asymp (R^3+t)^{-1/p}\quad(0<t<|E|),\qquad
 \norm{\curl v}_{p,q;E}\asymp\big(\log(S/R)\big)^{1/q}.
\]
Indeed, for finite $q$, splitting the rearrangement integral at $t=R^3$ gives a
bounded contribution below this scale and a logarithmic one above it.
For $q=\infty$ the supremum is comparable to one. Hence the norm on
$\Omega_q(R)$ grows like $(\log_2 R)^{(1-5/(2q))/q}$ for
$5/2<q<\infty$, while the weak norm on $\Omega_\infty(R)$ stays
comparable to one.

\subsubsection*{Spatial growth and amplitude distributions}
We next vary the size and location of the vorticity on disjoint
dyadic annuli. Fix a divergence-free $\phi\in C_c^\infty(A_1;\R^3)$
with $\eta=\curl\phi$ and $\norm\eta_\infty=1$. For $0\le c_k\le k$ set
\[
 v_c(x)=\sum_{k\ge1}c_k2^{-3k/5}\phi(2^{-k}x),\qquad
 f_c(x)=\curl v_c(x)=\sum_{k\ge1}c_k2^{-8k/5}\eta(2^{-k}x).
\]
The supports are disjoint and $c_k2^{-3k/5}\to0$, so $v_c$ is smooth
and tends to zero at infinity. Since $8p/5=3$, for integers $M\ge2$,
\[
 \int_{B_{2^M}}|f_c|^p\dx=\norm\eta_p^p\sum_{k<M}c_k^p,\qquad
 \norm{f_c}_{p,q;A_{2^k}}=c_k\norm\eta_{p,q;A_1}.
\]
Both examples below have finite Dirichlet integral. Indeed, disjointness
of the supports and $c_k\le k$ give
\[
 \int_{\R^3}|\nabla v_c|^2\dx
 =\norm{\nabla\phi}_2^2\sum_{k\ge1}c_k^2\,2^{-k/5}<\infty .
\]

\smallskip
\noindent\textit{A ball condition without a global weak bound.}
Choose $c_{2^n}=n$ for $n\ge1$ and $c_k=0$ otherwise. The nonzero
coefficients grow, but only logarithmically many occur below $M$.
Thus
\[
 \int_{B_{2^M}}|f_c|^p\dx\la(\log M)^{p+1}=o(M),\qquad
 \norm{f_c}_{p,\infty;\R^3}\ge n\norm\eta_{p,\infty;A_1}
 \quad(n\ge1).
\]
By monotonicity, $\int\limits_{B_R}|f_c|^p\dx=o(\log R)$. This gives both
hypotheses for vanishing in Theorem~\ref{balls} at $q=p$, even though
$f_c\notin L^{p,\infty}(\R^3)$.

\smallskip
\noindent\textit{An amplitude condition without decay of the spatial norms.}
We now keep the nonzero coefficients equal to one and introduce
increasingly long gaps. Let
\[
 \mathcal I=\mathbb N_{>0}\setminus\bigcup_{n\ge1}[n^2,n^2+n),\qquad
 c_k=\ind_{\mathcal I}(k),\qquad a_n=2^{-8(n^2+n)/5}.
\]
The bound $|f_c(x)|\la |x|^{-8/5}$ gives $f_c\in L^{p,\infty}$.
No shell with index $k\ge n^2+n$ contributes to the superlevel set
at $a_n$. Since the preceding $n$ shells are empty,
\[
 \{|f_c|>a_n\}\subset B_{2^{n^2}},\qquad
 a_n^p d_{f_c}(a_n)\la 2^{-3n}\to0 .
\]
For every $k\in\mathcal I$ the norm on $A_{2^k}$ has the same
positive value. As $A_{2^k}\subseteq E_q(2^k)$, the decay hypothesis
of Theorem~\ref{rings} fails for every $q$.
To test the ball condition, put $\sigma=|\{|\eta|>1/2\}|>0$.
Each $k\in \mathcal I$ with $k<M$ gives
\[
 (f_c)^*_{B_{2^M}}(t)\ge\tfrac12\,2^{-8k/5}
 \quad\text{if}\quad \tfrac12\sigma 2^{3k}<t<\sigma 2^{3k}.
\]
The intervals of $t$ are disjoint. Integrating over them gives,
for $0<q<\infty$,
\[
 \norm{f_c}_{p,q;B_{2^M}}^q
 \gtrsim \#\{k\in \mathcal I:k<M\}=\tfrac12 M+O(\sqrt M).
\]
For all sufficiently large $M$ and $2^M\le R<2^{M+1}$, monotonicity gives
\[
 \frac{\norm{f_c}_{p,q;B_R}}{(\log R)^{1/q}}
 \ge\frac{\norm{f_c}_{p,q;B_{2^M}}}{((M+1)\log2)^{1/q}}
 \gtrsim 1 .
\]
For $q=\infty$, fix any $k\in\mathcal I$. For all $R\ge2^{k+1}$,
\[
 \norm{f_c}_{p,\infty;B_R}\ge\norm{f_c}_{p,\infty;A_{2^k}}
 =\norm\eta_{p,\infty;A_1}>0 .
\]
Thus the normalized distribution tends to zero along $a_n$, while
the normalized ball norms stay bounded away from zero for every
$0<q\le\infty$.

\section*{Appendix. Sublinear growth at infinity}

\begin{proof}[Proof of Remark~\ref{rem:sublinear}]
First assume the bound in \eqref{weakgrowth} for some $0\le\nu<\infty$.
This covers all the main results except the weak $L^r$ corollary,
which we treat last.
Put $v=\mathcal B\omega$ as in the proof of Lemma~\ref{fieldslemma}.
Then $u-v$ is harmonic and
\[
 \norm v_{5,\infty;B_R}+\norm{\nabla v}_{p,\infty;B_R}\la\LL_R^\nu .
\]
For fixed $x$, the interior gradient estimate gives
\[
 |\nabla(u-v)(x)|
 \la R^{-1}\av_{B_R(x)}\big(|u(y)|+|v(y)|\big)\,\dd y=o(1).
\]
Thus $u=c+v$, where $c$ is the limit of the ball averages of $u$
since $\av\limits_{B_R}|v|\dx\la R^{-3/5}\LL_R^\nu$. The equation becomes
\[
 -\Delta v+(c\cdot\nabla)v=F,\qquad
 F=-(v\cdot\nabla)v-\nabla P,\qquad \divg v=0 .
\]
We may normalize $P=\CZ(v\otimes v)$. Indeed,
$\divg\divg(u\otimes u)=\divg\divg(v\otimes v)$, and the harmonic
pressure argument in Lemma~\ref{fieldslemma} applies with the averages
of $|u|$ and $|u|^2$ in place of the corresponding suprema, since both
averages are bounded on large balls. The product and localization
estimates in that lemma then give
$\norm F_{\kappa,\infty;B_R}\la\LL_R^{2\nu}$.

\smallskip
\noindent\textit{Nonzero drift.}
Rotate coordinates so that $c=b e_1$ with $b>0$.
We show that \eqref{weakgrowth} alone now forces $v=0$.
The key is the improved estimate
\[
 \norm v_{L^d(B_R)}\la\LL_R^{2\nu+1},\qquad d=15/4 .
\]
Set $(a_1,a_2,a_3)=(7/4,1,1)$, so $\sum\limits_j a_j=d$. In this proof
we use the anisotropic dilation
$K_t(x)=t^{-d}K(t^{-a_1}x_1,t^{-1}x_2,t^{-1}x_3)$
for any smooth kernel $K$ supported in $B_1$.
For $1<h<d$ and $t\ge1$,
\[
 \norm{K_t*g}_{L^d(B_R)}
 \la t^{1-d/h}\norm g_{h,\infty;B_{R+t^{7/4}}}.
\]
To see this, recall that for $h>1$ the weak $L^h$ quasi-norm is
equivalent to the norm
\[
 \norm g^{\#}_{h,\infty;D}
 =\sup_{\substack{E\subset D\\0<|E|<\infty}}
     |E|^{1/h-1}\int_E|g|\dx .
\]
The upper bound follows from \eqref{holder} with exponent one, and
the reverse bound follows by taking superlevel sets. For $x\in B_R$
we may restrict $g$ to $D=B_{R+t^{7/4}}$. Applying Fubini's theorem
on each measurable $E\subseteq B_R$ and using $\norm{K_t}_1=\norm{K}_1$,
we obtain
\[
 \norm{K_t*g}_{h,\infty;B_R}\la \norm g_{h,\infty;D}.
\]
Since $|\supp K_t|\la t^d$ and $\norm{K_t}_\infty\la t^{-d}$,
\eqref{holder} gives
$\norm{K_t*g}_{L^\infty(B_R)}\la t^{-d/h}\norm g_{h,\infty;D}$.
Interpolation between these bounds yields the factor $t^{1-d/h}$.

Choose $\rho\in C_c^\infty(B_1)$ of integral one and set
$K^{(j)}(z)=z_j\rho(z)$. Differentiating the average gives
\[
 t\partial_t(\rho_t*v)
 =-\sum_{j=1}^3 a_j t^{a_j}K^{(j)}_t*\partial_j v .
\]
In the first term use $b\partial_1v=\Delta v+F$ and transfer one
derivative of $\Delta v$ to the kernel, at a cost of at most $Ct^{-1}$.
Since $1-d/p=-1$ and $1-d/\kappa=-7/4$, for $1\le t\le R^2$ we get
\[
 \norm{t\partial_t(\rho_t*v)}_{L^d(B_R)}
 \la (t+t^{3/4})t^{-1}\LL_R^\nu
     +t^{7/4}t^{-7/4}\LL_R^{2\nu}\la\LL_R^{2\nu}.
\]
At $t=1$, the fundamental theorem of calculus gives
\[
 v(x)-(\rho_1*v)(x)
 =\int \rho(z)\int_0^1 (z\cdot\nabla)v(x-\theta z)\,\dd\theta\dz .
\]
For $x\in B_R$ and $z\in\supp\rho$ all translates lie in $B_{R+1}$.
Using the same equivalent norm with $h=p$ and applying Fubini's
theorem, we obtain
\[
 \norm{v-\rho_1*v}_{p,\infty;B_R}
 \la \norm{\nabla v}_{p,\infty;B_{R+1}}\la\LL_R^\nu .
\]
Interpolating with the weak $L^5$ bound gives the same estimate in
$L^d(B_R)$. At the other endpoint we use only the $L^\infty$ estimate,
which also holds for $h=5>d$. Indeed, $|\supp\rho_t|\la t^d$ and
$\norm{\rho_t}_\infty\la t^{-d}$, so \eqref{holder} gives, for $t\ge1$,
\[
 \norm{\rho_t*v}_{L^\infty(B_R)}
 \la t^{-d}|\supp\rho_t|^{4/5}\norm v_{5,\infty;B_{R+t^{7/4}}}
 \la t^{-d/5}\norm v_{5,\infty;B_{R+t^{7/4}}}.
\]
Taking $t=R^2$ and using $2d/5=3/2$, we obtain
\[
 \norm{\rho_{R^2}*v}_{L^d(B_R)}
 \la R^{3/d}\norm{\rho_{R^2}*v}_{L^\infty(B_R)}
 \la R^{4/5-3/2}\LL_R^\nu .
\]
Integration in $\dd t/t$ proves the improved estimate.

By \eqref{ballop}, $\norm P_{L^{d/2}(B_R)}\la\LL_R^{4\nu+2}$.
Take $C_R=\{|x_1|<R^2,\ |(x_2,x_3)|<R\}$ and test the equation for
$v$ against $v$ times a smooth cutoff equal to one on $C_R$ and
supported in $C_{2R}$. Choose the cutoff by scaling a fixed function
of $(x_1/R^2,x_2/R,x_3/R)$. Its axial derivative and Laplacian are
$O(R^{-2})$. Since $|C_{2R}|\asymp R^4$ and $C_{2R}\subset B_{5R^2}$,
we obtain
\[
 \begin{aligned}
 \int_{C_R}|\nabla v|^2\dx
 &\la R^{-2}\int_{C_{2R}}|v|^2\dx
   +R^{-1}\int_{C_{2R}}(|v|^3+|P||v|)\dx\\
 &\la (R^{-2/15}+R^{-1/5})\LL_R^{6\nu+3}\longrightarrow0 .
 \end{aligned}
\]
Hence $v$ is constant and its ball averages force $v=0$.

\smallskip
\noindent\textit{Zero drift.}
Here $u=v$. We record the changes needed to dispense with the
pointwise limit at infinity in the preceding proofs.
The bounds in Lemma~\ref{fieldslemma} hold as before. The large-ball
averages and the translation estimate in Section~\ref{preenergy}
show that $V$ is locally bounded and locally Lipschitz. If
$u\not\equiv0$, then $V>0$, so on each compact set $V$ is bounded
above and bounded away from zero. Thus only finitely many velocity
levels $U$ meet that set, and the partition in Section~\ref{flux}
remains locally finite.

In the estimate of $\nabla^4Y_T$ in Section~\ref{transport},
it suffices to take the supremum of $|\widetilde u-\ell w(x)|$ over
$B_T$. For fixed $x,\ell$ this is $O(T)$, which suffices in view of
the factor $T^{-4}$.

In the boundary flux estimate of Proposition~\ref{one}, use
$\ell\la N^{-1}$ only where $V\le1$. On the remaining set, the
bound $|Qu-Bw|\la JV$ gives the additional error
\[
 R^{-1}\int_{A_R\cap\{V>1\}}JV\dx
 \la R^{-1}\Lambda_R^3|\{V>1\}\cap A_R|^{2/5}
 \la R^{-1}\Lambda_R^5 .
\]
This is absorbed in \eqref{onebound}. In the pressure argument of
Section~\ref{smallampl}, use $|u|\la R^{1/2}|u|^{1/2}$ on $A_R$.
The bounds $u\in L^{5,\infty}$ and $Q\in L^{5/2,\infty}$ give
\[
 R^{-1}\int_{A_R}|u|Q_+^2\dx
 \la R^{-1/2}|A_R|^{1/10}=O(R^{-1/5}).
\]
The proofs now yield the same energy conclusions, and whenever
$\nabla u=0$ the vanishing ball averages give $u=0$.
If the original condition on $d_u$ is used in
Theorem~\ref{distribution}, it already forces $c=0$, since for
$c\ne0$ the weak $L^5$ bound on $v$ gives $d_u(|c|/2)=\infty$.

\smallskip
\noindent\textit{Weak annular bounds below $15/8$.}
Suppose $1<r<p$ and $\norm{\omega}_{r,\infty;A_R}=O(1)$.
Summing over dyadic annuli gives
$\norm{\omega}_{r,\infty;B_R}\la\LL_R^{1/r}$.
Put $r^*=3r/(3-r)>3/2$. The same harmonic argument with $r$ in
place of $p$ gives $u=c+\mathcal B\omega$, with
\[
 \av_{B_R}|u-c|\dx\la R^{-3/r^*}\LL_R^{1/r}\longrightarrow0 .
\]
By \eqref{ringop}, $\norm{u-c}_{r^*,\infty;A_R}=O(1)$.
Fix $3/2<h<\min(r^*,3)$. For $|x|>6$ we have
$B_2(x)\subset A_{2|x|/3}$. Applying \eqref{holder} on $B_2(x)$
for large $|x|$ and using smoothness for the remaining centers, we
obtain a bound on $\norm u_{L^h(B_2(x))}$ independent of $x$.

We give the local estimate that converts this bound into a uniform
bound on $\omega$. Write $E(t)=\int\limits_{B_t(x)}|\nabla u|^2\dx$.
For $1\le a<t\le2$ choose $\chi\in C_c^\infty(B_t(x))$ with
$0\le\chi\le1$, $\chi=1$ on $B_a(x)$ and $|\nabla\chi|\la(t-a)^{-1}$.
Since $\divg u=0$, we have $\int u\cdot\nabla\chi\dx=0$.
The divergence solver \cite[Ch.~III]{Galdi} therefore gives
$z\in W^{1,3}_0(B_t(x))$ with
\[
 \divg z=u\cdot\nabla\chi,\qquad
 \norm{\nabla z}_{L^3(B_t(x))}\la(t-a)^{-1}U,\qquad
 U=\norm u_{L^3(B_t(x))}.
\]
As in \cite[\S\,2.1]{Seregin}, we test the equation with the
divergence-free field $\chi u-z$ and integrate by parts. This gives
\[
 \begin{aligned}
 E(a)&\la(t-a)^{-1}\big(E(t)^{1/2}U+U^3\big),\\
 U&\la 1+E(t)^{\theta/2},\qquad
 \theta=\frac{1/h-1/3}{1/h-1/6}<\frac23 ,
 \end{aligned}
\]
where the second estimate follows by interpolating the uniform $L^h$
bound with the Sobolev--Poincar\'e bound
$\norm u_{L^6(B_t(x))}\la 1+E(t)^{1/2}$.
The powers $(1+\theta)/2$ and $3\theta/2$ of $E(t)$ are both less
than one. Young's inequality thus gives
$E(a)\le\eps E(t)+C_\eps(t-a)^{-m}$ for some $m>0$.
Taking $t_j=2-2^{-j}$ and $0<\eps<2^{-m}$, we obtain
\[
 E(1)\le \eps^n E(2)+C_\eps\,2^m
                 \sum_{j=0}^{n-1}(\eps\,2^m)^j .
\]
For each fixed $x$ the first term tends to zero as $n\to\infty$.
The sum is bounded independently of $x$, so $u$ has a uniform
$W^{1,2}(B_1(x))$ bound.

We next control the pressure on a ball $D=B_t(x)$ with $0<t\le1$.
Write $(f)_D=\av\limits_D f$ and fix $1<\sigma<\infty$ with
$1/\sigma+1/\sigma'=1$. For $g\in L^{\sigma'}(D)$ the same
divergence solver gives $z\in W^{1,\sigma'}_0(D)$ satisfying
\[
 \divg z=g-(g)_D,\qquad
 \norm{\nabla z}_{L^{\sigma'}(D)}\la\norm g_{L^{\sigma'}(D)} .
\]
Testing the equation with $z$ gives
\[
 \int_D(P-(P)_D)g\dx
   =\int_D(\nabla u-u\otimes u):\nabla z\dx .
\]
By duality,
\[
 \norm{P-(P)_D}_{L^\sigma(D)}
 \la \norm{\nabla u}_{L^\sigma(D)}
       +\norm{u\otimes u}_{L^\sigma(D)} .
\]
We now fix three pairs of radii, in the order
\[
 (t',t)=(3/4,1),\quad (1/2,3/4),\quad (1/4,1/2).
\]
For $D'=B_{t'}(x)$ and $D=B_t(x)$, the interior Stokes estimate
\cite{Galdi} gives
\[
 \norm u_{W^{2,\sigma}(D')}
 \la_{\sigma,t',t} \norm{(u\cdot\nabla)u}_{L^\sigma(D)}
      +\norm u_{L^\sigma(D)}+\norm{P-(P)_D}_{L^\sigma(D)} .
\]
The constant may depend on $\sigma$ and the two fixed radii but
is independent of the center $x$. We use the pressure bound on
each outer ball before passing to the corresponding inner ball.
First, $u\in L^6$ and $\nabla u\in L^2$ give $u\in W^{2,3/2}$.
Sobolev embedding gives $u\in L^{12}$ and $\nabla u\in L^3$.
Since $1/12+1/3=5/12$, the second step yields $u\in W^{2,12/5}$.
Now $u\in L^\infty$ and $\nabla u\in L^{12}$, so the last step
gives $u\in W^{2,12}$.
Sobolev embedding therefore yields $\omega\in L^\infty(\R^3)$.

The layer-cake estimate in the proof of the corollary to
Theorem~\ref{rings} now gives
$\norm{\omega}_{L^p(A_R)}=O(1)$. The finite energy conclusion just
proved for fixed annuli yields $\omega\in L^2(\R^3)$. Interpolating
the uniform weak $L^r$ bound with $\norm{\omega}_{L^2(A_R)}\to0$
gives $\norm{\omega}_{L^p(A_R)}\to0$. The vanishing criterion on
fixed annuli therefore gives $u\equiv c$.
\end{proof}

\subsection*{Acknowledgments}
We thank Dr. Wangzhe Wu for informing us that he independently proved the
Liouville-type theorem for \eqref{ns} with vorticity $\omega\in L^{15/8}(\R^3)$.

\subsection*{Conflict of interest statement}
The author states that there is no conflict of interest.

\subsection*{Data availability statement}
Data sharing is not applicable to this article as no datasets were generated or analysed for this study.

\subsection*{AI declaration}
The author acknowledges the use of generative AI tools in developing and checking mathematical arguments and in drafting and revising the
manuscript. The author takes full responsibility for the mathematical content.

\end{document}